\documentclass{article}

\usepackage[margin=1in]{geometry}
\usepackage{amsmath,amssymb,amsthm}
\usepackage{booktabs}
\usepackage[T1]{fontenc}
\usepackage{lmodern,microtype}
\usepackage{authblk}
\usepackage[hidelinks]{hyperref}
\hypersetup{
  pdfauthor={Rong-Xia Hao, Jianbing Liu, Yilun Luo, Chenhao Zha},
  pdftitle={2-factor Hamiltonian cubic bipartite graphs}
}

\newtheorem{conjecture}{Conjecture}
\newtheorem{theorem}{Theorem}
\newtheorem{lemma}[theorem]{Lemma}
\newtheorem{proposition}[theorem]{Proposition}
\newtheorem{claim}{Claim}

\newcommand{\E}{\mathbb E}
\newcommand{\id}{\mathbf{1}}

\title{2-factor Hamiltonian cubic bipartite graphs}

\author[1]{Rong-Xia Hao}
\author[1]{Jianbing Liu\thanks{Corresponding authors.}}
\author[1]{Yilun Luo\protect\footnotemark[1]}
\author[2]{Chenhao Zha\thanks{Co-first author.}}

\affil[1]{\small School of Mathematics and Statistics, Beijing Jiaotong University,
Beijing 100044, P.R. China. Emails: rxhao@bjtu.edu.cn (R.-X. Hao), jbliu1@bjtu.edu.cn (J. Liu),
23111519@bjtu.edu.cn (Y. Luo)}

\affil[2]{\small School of Electrical Engineering, Beijing Jiaotong University,
Beijing 100044, P.R. China. Email: 26521484@bjtu.edu.cn (C. Zha)}

\date{}

\begin{document}

\maketitle

\begin{abstract}
A graph is $2$-factor Hamiltonian if every $2$-factor is a Hamilton
cycle. Funk et al.~[\emph{Journal of Combinatorial Theory, Series B}
\textbf{87} (2003), 138--144] conjectured that every nonempty cubic
bipartite graph with this property is isomorphic to $K_{3,3}$, the
Heawood graph or a graph obtained from copies of these two graphs
by repeated star products. In this paper, we prove their conjecture.
We also show that every such graph has girth at most six.

\end{abstract}

\section{Introduction}\label{sec:intro}

All graphs are finite and simple. Unless otherwise stated, we follow
Bondy and Murty~\cite{BM} for notation and terminology. We write
$V(G)$ and $E(G)$ for the vertex set and edge set of a graph $G$,
and $v(G)$ and $e(G)$ for its order and size. A graph is
\emph{cubic} if every vertex has degree three. We write $G[A,B]$
for a bipartite graph with bipartition $(A,B)$ and call $A$ and
$B$ its colour classes.

For $S\subseteq V(G)$, let $G[S]$ be the subgraph induced by $S$
and put $\overline S=V(G)\setminus S$. We write $G-S$ for
$G[\overline S]$ and $G\setminus F$ for the graph obtained by
deleting a set $F$ of edges. The \emph{girth} $g(G)$ is the length
of a shortest cycle in $G$, with $g(G)=\infty$ if $G$ is a forest.
We write $g(S)=g(G[S])$. A walk is \emph{non-backtracking} if it
never immediately retraces an edge.
When the meaning is clear, we identify a vertex set with the
subgraph it induces and a cycle with its vertex set.

For disjoint vertex sets $S,T$, let $E[S,T]$ denote the set of
edges joining $S$ to $T$, and put $e(S,T)=|E[S,T]|$. The
\emph{edge cut} $\partial(S)=E[S,\overline S]$ has \emph{shores}
$S$ and $\overline S$. Its size is the degree
$d(S)=|\partial(S)|$ of $S$. We call the cut \emph{cyclic} if
each shore contains a cycle, and \emph{nontrivial} if each shore has
at least two vertices. We write $N_G(x)$ for the set of neighbours
of $x$ and $N_G(X)=\bigcup_{x\in X}N_G(x)$ for a set $X$ in
one colour class. We omit the subscript when the graph is clear.
For such a set $X$, put
\[
 \langle X\rangle=X\cup N(X),\qquad h(X)=|N(X)|-|X|.
\]
In a bipartite graph $H$, a set $X$ in one colour class is
\emph{deficient} if $|N_H(X)|<|X|$.
For $S\subseteq V(G)$, we call $I(S)=\{x\in S:N_G(x)\subseteq S\}$
the \emph{interior} of $S$ and the vertices in $S\setminus I(S)$
the \emph{marks} of $S$.

A \emph{matching} is a set of pairwise independent edges. It is
\emph{perfect} if it covers every vertex. A matching \emph{extends}
to a perfect matching if it is contained in one. For an integer
$k\ge0$, a \emph{$k$-factor} is a spanning $k$-regular subgraph.
Thus a $1$-factor is a perfect
matching, and a $2$-factor is a union of disjoint cycles covering all
vertices. A \emph{Hamilton cycle} is a spanning cycle. A graph is
\emph{$2$-factor Hamiltonian} (2FH) if every $2$-factor is a
Hamilton cycle. In a cubic graph, the $2$-factors are precisely the
graphs $G\setminus M$, where $M$ ranges over the perfect matchings
of $G$. A \emph{$1$-factorisation} is a partition of the edge set
into perfect matchings. In a cubic graph, the three matchings in
such a partition are the colour classes of a proper $3$-edge colouring,
and conversely.

The \emph{star product} of two disjoint cubic graphs is obtained by
deleting one vertex from each graph and joining the neighbourhoods
of the deleted vertices by a matching of size three.
The choice of the deleted vertices and of the matching is part of the
construction.
The \emph{Heawood graph} is the incidence graph of the Fano plane.

Which regular bipartite graphs of degree at least two have the
property that every $2$-factor is a Hamilton cycle?
Funk, Jackson, Labbate and Sheehan~\cite{FJLS}
proved that a regular bipartite 2FH graph of degree at least two has
degree two or three. A $2$-regular 2FH graph is a cycle. The problem
therefore reduces to the cubic case.

Both $K_{3,3}$ and the Heawood graph are 2FH. The star product of
two cubic bipartite 2FH graphs is again a cubic bipartite 2FH
graph~\cite{FJLS,LR}. Matsumoto, Noguchi and Yashima~\cite{MNY} showed that
the star product preserves the 2FH property for two cubic 2FH
graphs even if only one of them is bipartite.

Funk et al.~\cite{FJLS} proposed the following conjecture.

\begin{conjecture}\label{conj:fjls}
Every nonempty cubic bipartite 2FH graph can be obtained from
copies of $K_{3,3}$ and the Heawood graph by taking zero or more
star products.
\end{conjecture}

In a cubic bipartite graph $G$, the complement of a perfect matching
$M$ is a union of even cycles. If there are $r$
cycles, alternating two colours on each of them gives exactly
$2^{r-1}$ unordered decompositions of $G\setminus M$ into two
perfect matchings. Thus the graph is 2FH if and only if each perfect
matching belongs to a unique $1$-factorisation~\cite{Lab00}.
Funk and Labbate~\cite{FL} proved that a regular bipartite graph with
this uniqueness property has degree at most three. Romaniello and
Zerafa~\cite{RZ} gave another characterisation. A cubic
bipartite graph is 2FH if and only if every perfect matching lies in
at least two Hamilton cycles.

Aldred et al.~\cite{AFJLS} proved that a regular bipartite graph
has degree at most three even under the weaker assumption that
all its $2$-factors are isomorphic. Abreu et al.~\cite{ADJLS} studied
the still weaker condition that the numbers of cycles in any two $2$-factors
have the same parity. They showed that among essentially
$4$-edge-connected cubic bipartite graphs with this property, only
$K_{3,3}$ contains a $4$-cycle. A cubic graph is
\emph{essentially $4$-edge-connected} if it is $3$-edge-connected
and every edge cut of size three is trivial.

Diwan~\cite{Diwan} proved that every bridgeless planar cubic graph of
order at least six has a disconnected $2$-factor. It follows that no
nonempty planar cubic bipartite graph is 2FH. Indeed, such a graph
has at least six vertices, and by K\"onig's edge
colouring theorem~\cite{BM} it has a $1$-factorisation. Each edge
lies on a cycle in the union of two of the $1$-factors, so the
graph has no bridge.

The three new edges in a star product form a nontrivial edge cut.
This suggests studying cubic bipartite 2FH graphs that admit no
such decomposition. Gorsky, Johanni and Wiederrecht~\cite{GJW}
showed that it suffices to consider \emph{cubic braces}. A cubic
brace is a connected cubic bipartite graph in which every matching
of size at most two extends to a perfect matching. This is the
$2$-extendability condition of Plummer~\cite{Plummer}.

A graph $G$ is \emph{Pfaffian} if it admits an orientation in which,
for every even cycle $C$ such that $G-V(C)$ has a perfect matching,
an odd number of edges of $C$ point in the direction of a traversal
of $C$. Gorsky et al.~\cite{GJW} proved that the Heawood graph is
the only Pfaffian cubic brace that is 2FH.

Goedgebeur~\cite{Go} verified the conjecture for graphs of order at
most $40$ and for graphs of girth at least eight and order at most
$48$. Abreu et al.~\cite{AGJRV} extended these bounds to $42$ and
$52$, respectively.

Our main result settles Conjecture~\ref{conj:fjls}.

\begin{theorem}\label{main}
Every nonempty cubic bipartite 2FH graph is isomorphic to $K_{3,3}$, the
Heawood graph or a graph obtained from copies of these two graphs by
repeated star products. In particular, each such graph has girth at most six.
\end{theorem}

The rest of the paper is organised as follows.
Section~\ref{sec:prelim} collects preliminary results on matchings,
edge cuts and non-backtracking walks.
Section~\ref{sec:girth} deals with induced subgraphs of large girth.
We prove Theorem~\ref{main} in Section~\ref{sec:proof}.

\section{Preliminaries}\label{sec:prelim}

In this section we collect the key lemmas and tools used in the
proof of Theorem~\ref{main}. We first study perfect matchings and
cyclic edge cuts. We then relate short cycles to edge cuts and
derive bounds on the orders of induced subgraphs.

Suppose that Conjecture~\ref{conj:fjls} is false. For the remainder
of the paper, let $G$ denote a fixed counterexample of minimum order.
The reduction of Gorsky, Johanni and Wiederrecht~\cite{GJW} implies
that $G$ is a brace. In particular, we may extend any two independent
edges to a perfect matching.
Using Labbate's results on $1$-factorisations~\cite{Lab01,Lab02},
Funk et al.~\cite{FJLS} showed that a smallest counterexample has
girth at least six and that every cyclic edge cut in such a
counterexample has size at least four. Until the end of the proof of
Lemma~\ref{jump}, let $A$ and $B$ denote the two colour classes of $G$.

If $G[S]$ is a forest with $c$ components, then it has $|S|-c$ edges.
Summing the degrees of the vertices of $S$ in $G$ gives
\begin{equation}\label{eq:forest}
 d(S)=|S|+2c.
\end{equation}
For $S\subseteq V(G)$, let $m_A$ and $m_B$ denote the numbers of edges
of $\partial(S)$ with an end in $S\cap A$ and $S\cap B$, respectively.
For a perfect matching $M$ of $G$, let $m_A'$ and $m_B'$ be the
corresponding counts for $M\cap\partial(S)$. Counting degrees in the
two colour classes, first in $G$ and then in $M$, gives
\begin{equation}\label{eq:balance}
 m_A-m_B=3(|S\cap A|-|S\cap B|)=3(m_A'-m_B').
\end{equation}
For $X$ in one colour class, every edge leaving $\langle X\rangle$
joins a vertex of $N(X)$ to a vertex outside $\langle X\rangle$.
Thus~\eqref{eq:balance} gives $d(\langle X\rangle)=3h(X)$.

Fix an edge cut and label its edges. On each shore, replace each cut
edge by a pendant edge incident with the same vertex and bearing the
same label. A colouring of the shore includes the pendant edges.
We consider matchings covering all original vertices of the shore
but not necessarily the new leaves. Such a matching \emph{selects} the labels of its
pendant edges. A perfect matching of $G$ selects the labels of
its cut edges, and a colour selects the labels of the edges of
that colour. Selecting a set means selecting precisely its members.

For a matching covering a shore, the same count gives~\eqref{eq:balance},
with $m_A',m_B'$ counting the labels selected at vertices of $A,B$,
respectively. We disregard isolated new leaves in the complement
of the matching. Its paths pair the unselected labels.

Two matchings on opposite shores that select the same labels combine
to form a perfect matching of $G$. Its complement is a Hamilton cycle,
so neither shore contains a cycle in the complement of its matching.
If more than two labels are unselected, the two pairings cannot
have a pair in common, since the corresponding two paths would form
a cycle missing the other unselected edges. In a proper $3$-edge
colouring, omitting a colour leaves the subgraph formed by the
other two colours. A path alternating between these two colours has
end edges of the same colour if and only if it has odd length.
If the first and last edges are pendant edges, the path has odd
length if and only if their ends on the shore lie in opposite
colour classes.

The following identity compares path pairings from different
colourings of a shore.

\begin{lemma}\label{lem:sign}
Suppose that, on one shore of an edge cut, all ends of the cut edges
lie in the same colour class, which has $n$ vertices on that shore.
Fix a proper $3$-edge colouring of the shore in which the edges of
any two colours form a union of paths. By~\eqref{eq:balance}, each
colour occurs on the same number $m$ of labels. Order the labels of each colour. For distinct
$i,j\in\{1,2,3\}$, the paths of colours $i$ and $j$ define a
bijection $\sigma_{ij}$ from the labels of colour $i$ to those of
colour $j$. We take the sign of $\sigma_{ij}$ with respect to the
given orders on the two sets of labels. Then
\begin{equation}\label{eq:sign}
 \operatorname{sgn}(\sigma_{12})\operatorname{sgn}(\sigma_{23})
 \operatorname{sgn}(\sigma_{31})=(-1)^{n-m}.
\end{equation}
\end{lemma}

\begin{proof}
Add $m$ vertices to the smaller colour class. For each colour, attach
the pendant edges of that colour to the new vertices in the order of
their labels. Each colour $i\in\{1,2,3\}$ now gives a bijection
$f_i$ from the larger original class to the enlarged class. The
signs of the relative permutations $f_j^{-1}\circ f_i$ for
$(i,j)=(1,2),(2,3),(3,1)$ multiply to one. For each such pair,
permute the new ends of the edges of colour $i$ according to $\sigma_{ij}$ so
that each path closes separately. This multiplies the sign of
the relative permutation by $\operatorname{sgn}(\sigma_{ij})$.
The resulting permutation has $m$ cycles on $n$ vertices and
hence has sign $(-1)^{n-m}$. Multiplying over the three pairs
gives~\eqref{eq:sign}.
\end{proof}

\begin{lemma}\label{cuts}
Every cyclic edge cut of $G$ has size at least eight, and $G$ has
girth at least eight.
\end{lemma}
\begin{proof}
We exclude cyclic cuts in increasing order of size. The edges of
a smallest cyclic cut are independent. Indeed, a vertex incident
with at least two edges of the cut lies on no cycle in its own shore,
so moving it to the opposite shore gives a smaller cyclic cut.

No perfect matching contains every edge of a cut with two nonempty
shores, since its complement would be disconnected. Every edge lies
in a perfect matching by K\"onig's edge colouring theorem. For a cut
of size two, \eqref{eq:balance} forces a perfect matching containing
one of its edges to contain both. This excludes cuts of sizes one
and two. For a smallest cyclic cut of size three or four, choose
two edges of the cut whose ends on one shore lie in the same colour
class and extend them to a perfect matching. Equation~\eqref{eq:balance}
rules out such a matching for a cut of size three and forces it to
contain all four edges for a cut of size four.

For a cyclic cut of size five, \eqref{eq:balance} shows that on each
shore four ends lie in one colour class and one lies in the other.
Label the corresponding edges $e,a,b,c$ and $u$, respectively. Extend $a,b$
to a perfect matching. By~\eqref{eq:balance}, it selects exactly
$a,b,u$. Colour the complementary Hamilton cycle alternately with
two further colours. These colours select $e$ and $c$, respectively.
On omitting the colour of $e$, parity forces $u$ to pair with $a$
or $b$, and the two shores must give different partners. Among all
matchings selecting $e$ alone, a given partner of $u$ can occur on
only one shore. Repeating the argument for each pair from $\{a,b,c\}$
would therefore give a proper $2$-colouring of the triangle $abc$,
with the two shores as colours.

For a cyclic cut of size six, \eqref{eq:balance} gives two cases.
On either shore, all six ends lie in one colour class, or three
lie in each class. In the first case, regard the labels as the
vertices of $K_6$. Each matching covering a shore selects a pair of labels
$d$. Every pair $d$ extends to a perfect matching of $G$. Thus, on
either shore, the complement of any matching selecting $d$ consists
of two paths. The two corresponding pairs, together with $d$, form
a $1$-factor of $K_6$.

On each shore, mark a $1$-factor if no proper $3$-edge colouring of
that shore gives its three pairs as the colour classes on the cut.
For a matching selecting $d$, alternating the other two colours
independently on the two complementary paths gives either of the
other two $1$-factors containing $d$. Conversely, in any colouring
with $d$ as a colour class on the cut, the complementary paths pair
labels of different colours. Thus a $1$-factor containing $d$ is
marked precisely when every matching selecting $d$ gives that
$1$-factor by the path pairing. For each $d$, the two shores give
nonempty disjoint sets of possibilities among the three $1$-factors
containing $d$. At least one set is a singleton. Hence the marked
$1$-factors together cover $E(K_6)$, and those on each shore are
pairwise edge-disjoint.

Choose a shore with at least as many marked $1$-factors as the other.
It has at least three. Deleting three of them from $K_6$ leaves a
$6$-cycle or two disjoint triangles. In the latter case this shore
has no fourth marked $1$-factor. The other shore therefore has at most
three, each covering at most two edges of the triangles. To cover all
six edges, it must have three, each containing two triangle edges.
Their three edges between the triangles form a perfect matching.
Deleting these three $1$-factors from $K_6$ leaves a $6$-cycle.

We may thus choose a shore $H$ and three marked $1$-factors whose
deletion leaves a $6$-cycle in $K_6$. Number its vertices
$0,1,\ldots,5$ in cyclic order. An edge of $K_6$ joining opposite
vertices of this cycle is a \emph{diameter}. The other available
edges form two disjoint triangles, so each of the three $1$-factors
contains a diameter and hence exactly one. For distinct
$i,j\in\{0,\ldots,5\}$, write $ij$ for the pair $\{i,j\}$.
Vertical bars separate the pairs in a $1$-factor or a path pairing.
In a colouring, they separate the colour classes on the cut.
Thus the three marked $1$-factors are
\[
 02|14|35,\qquad 03|15|24,\qquad 04|13|25.
\]
Fix either of the two alternating perfect matchings of the $6$-cycle.
Replace the opposite shore by a claw $K_{1,3}$. Assign a distinct
leaf to each pair of the fixed matching and join it to the ends
in $H$ of the two corresponding cut edges, retaining their labels.
A matching covering the claw selects two labels at distinct leaves,
and every such pair $d$ is possible. Let
$\pi_{\mathrm{cl}}(d)$ be the resulting path pairing on the claw
and let $\mathcal P_H(d)$ be the set of path pairings on $H$
obtained by selecting $d$. We claim that for every pair $d$
selectable on the claw,
\begin{equation}\label{eq:claw}
 \pi_{\mathrm{cl}}(d)\notin\mathcal P_H(d).
\end{equation}

If $d$ belongs to one of the three marked $1$-factors, that factor
determines the pairing on $H$. The claw, however, pairs the two
labels at the unused leaf, which form an edge of the $6$-cycle.
Otherwise $d$ is an edge of the $6$-cycle. By symmetry, take $d=01$
and the leaf pairs $05,12,34$. If the pairing
$\pi_{\mathrm{cl}}(01)=25|34$ occurred on $H$, alternating colours
on the two paths would give a colouring $01|24|35$. The marked
$1$-factors force the pairings $03|15$ and $02|14$ when $24$ and
$35$ are selected, respectively. Arrange the labels of each colour
in increasing order. Omitting the colours in turn from left to right
gives signs $-,+,+$ for $01|24|35$. Selecting $03$ instead and
alternating colours gives $03|14|25$ with signs $-,+,-$. The
products have opposite signs, contrary to~\eqref{eq:sign}.

For either choice of leaf pairs, every perfect matching of the new
graph selects a pair $d$ on the claw. By~\eqref{eq:claw}, the two
path pairings on the remaining four labels are distinct and hence
together give a single cycle. Both new graphs are therefore cubic,
bipartite and 2FH. They are smaller than $G$, since the discarded
shore contains a cycle and the six edges of the cut have distinct
ends on it.

Neither graph has a nontrivial $3$-edge cut. Cuts of size one or two are
excluded as before. In a nontrivial $3$-edge cut, the shore
avoiding the centre of the claw contains at most one leaf, since
otherwise moving the centre reduces the cut. If the leaf is present,
it has $a\le2$ neighbours in the shore. Removing it changes the cut
size by $2a-3\le1$. The resulting set thus gives a cut of size at
most four in $G$ with both shores of order at least three.
Indeed, a nontrivial shore of
a $3$-edge cut contains a cycle by~\eqref{eq:forest} and hence
has at least four vertices. By~\eqref{eq:forest}, the cut in $G$
is cyclic, a contradiction. By minimality, both new graphs must
be isomorphic to the Heawood graph. A star product has a nontrivial
$3$-edge cut, and deleting the claw leaves a cycle in $H$, which
rules out $K_{3,3}$. Thus $H$ is a copy of $K_4$ with every edge
subdivided once. Only vertices subdividing opposite edges of
$K_4$ can share a leaf without creating a $4$-cycle. This allows
only one choice of leaf pairs, a contradiction.

In the second case, we first show that $v(G)\ge16$. A $4$-cycle
would leave a forest of order at most two by~\eqref{eq:forest},
giving $G\cong K_{3,3}$. Thus each pair of vertices in $A$ has
at most one common neighbour. Counting the pairs with a common
neighbour gives $3n\le\binom n2$, where $n=|A|$. Equality gives
the Fano plane, since the three points on any line determine the
three partitions of the other four points into pairs. In that case
$G$ would be the Heawood graph. Hence $n\ge8$.

Suppose now that a cyclic cut of size six has three ends of each
colour on each shore. If $G$ contains a $6$-cycle, choose the cut defined by this cycle,
which is cyclic since $v(G)\ge16$. Otherwise both shores of the
cut have order at least ten. Indeed, a shore of order eight would
be an $8$-cycle with a chord, and each shore has even order.
On at least one shore, deleting the six ends leaves a graph with
no perfect matching, since otherwise a perfect matching of $G$
would contain the entire cut. By Hall's theorem~\cite{Hall}, the
remaining graph has a deficient set $X$. Only three vertices of
the opposite colour were deleted, so $h(X)\le2$. The cut of $\langle X\rangle$ has
size at most six, and all its ends in $\langle X\rangle$ have
the same colour. As the opposite shore still contains a cycle,
the preceding cases imply that $\langle X\rangle$ induces a forest.
Equation~\eqref{eq:forest} gives
$3h(X)\ge2|X|+h(X)+2$, so $|X|=1$.

The sole vertex of $X$ is adjacent to all three deleted ends of the
opposite colour. Move it and its three neighbours to the other
shore. The new cut has size six, with all ends on the remaining
shore in one colour class. This shore therefore induces a forest
of order at most four. The original shore had order at most eight,
so $G$ must contain a $6$-cycle. Since no edge of the cut meets $X$, the
shore containing $X$ cannot be the chosen $6$-cycle. We conclude
that $v(G)\le8+6$, a contradiction.

Suppose that a cyclic cut of size seven exists. On each shore $H$,
write $A_H,B_H$ for the colour classes of $G[H]$ so that five ends lie
in $A_H$ and two in $B_H$, as required by~\eqref{eq:balance}. Let $L$
be the set of ends in $A_H$ and let $u,v$ be the ends in $B_H$.
Identify each edge of the cut with its end on the shore under consideration.
Since $G$ is bipartite, the same five edges correspond to $L$ on
both shores. We use the same labels $u,v$ on both shores as well.
We claim that deleting any two members of $L$ and any $s\in B_H$
leaves a graph with a perfect matching. Otherwise, take a
deficient set $Y\subseteq B_H\setminus\{s\}$ in the remaining
graph. Put $W=N_{G[H]}(Y)$, $p=|W\cap L|$ and $w=|W|-|Y|$. Then
$w\le\min\{1,p-1\}$, and $R=H\setminus(Y\cup W)$ contains $s$.
Counting the edges leaving $R$ gives $d(R)=7+3w-2p\le6$. Hence $R$ induces
a forest. But $R$ contains at least $5-p$ vertices of $A_H$ and has
$1-w$ more vertices of $A_H$ than of $B_H$. Thus
\[
 7+3w-2p=d(R)\ge |R|+2\ge 2(5-p)-(1-w)+2,
\]
which forces $w\ge2$, a contradiction.

Fix $e\in L$ and put $J_e=L\setminus\{e\}$. On each shore, draw an
arc $a\to b$ on $J_e$ if some matching selecting only $e$ pairs $u$
with $a$ and $v$ with $b$. The other two labels in $J_e$ are then
paired. The two shores cannot share a tail, a head or an underlying
edge, since each would give a common path pair.

For each $x\in J_e$, either some arc avoids $x$ or all three pairs
in $P=J_e\setminus\{x\}$ occur as path pairs in matchings selecting
only $e$. Indeed, suppose a matching selects precisely $P\cup\{u,v\}$.
The complement consists of a path joining $e$ to $x$ and possibly
some even cycles. Alternating two colours on these components gives
$e,x$ different colours. On omitting the colour of $e$, the labels
$u,v$ and those in $P$ have one colour and $x$ has the other.
By parity, $u$ and $v$ pair with distinct labels in $P$, giving
an arc avoiding $x$.
If no such matching exists, deleting $P\cup\{u,v\}$ leaves a graph
with no perfect matching. By Hall's theorem, the remaining part
of $B_H$ contains a deficient set $Y'$. Only the three vertices
of $P$ can be missing from its neighbourhood in $G$, so $h(Y')\le2$. As in
the case of a cut of size six, $Y'$ consists of a single vertex $s$ with
$N(s)=P$. For each $z\in P$, take a perfect matching after deleting
$e,z,s$ and add $sz$ and the edge of the cut at $e$. The two labels in
$P\setminus\{z\}$ are then paired through $s$.

Suppose the second alternative holds on one shore. No arc on the
opposite shore uses $x$, since the remaining pair would lie in $P$.
On that shore, the second alternative fails for every $z\in P$,
as any two triangles on $J_e$ share an edge. Thus for each $z\in P$
there is an arc avoiding $z$, and these arcs contain an orientation
of the triangle on $P$. Some $z$ is both a head and a tail. This
rules out $u,v$ as partners of $z$ on the first shore. The arc
avoiding $z$ also pairs $z$ with $x$, leaving no partner for $z$
on the first shore when the two labels in $P\setminus\{z\}$ are
paired.

Each shore therefore has an arc avoiding each vertex. It must have
two disjoint arcs. Otherwise its underlying edges would be pairwise
intersecting with no common vertex and hence would form a triangle.
An arc on the opposite shore avoiding the fourth vertex would then
share an underlying edge with this triangle. Thus each shore uses
at least two tails and two heads. Since the shores share neither
tails nor heads, each uses exactly two of each. The two disjoint
arcs partition $J_e$ into tails and heads, with the roles interchanged
on the opposite shore. Together the two pairs of disjoint arcs
exhaust the edges of the resulting $K_{2,2}$. Since the roles of
the vertices are fixed on each shore and no underlying edge is
shared, these are the only arcs.

For each fixed $e$, the pair $uv$ cannot occur on both shores. Hence
one shore has a three-element set $T\subsetneq L$ such that, for
each $e\in T$, selecting $e$ alone never pairs $u$ with $v$.
On this shore, count the incidences $(e,D)$ in which $e\in T$ and
$D$ is a pair in $J_e$ with an arc directed from
$D$ to $J_e\setminus D$. For fixed $e$, each of the two arcs gives
two such pairs, and the pair of tails occurs twice. Thus there
are exactly nine incidences.

For every pair $D\subsetneq L$, the deletion property gives a matching
selecting $D\cup\{u\}$. Two of the three remaining labels in $L$
are paired. By alternating colours independently on the two
paths, we can make either of these two labels the sole label of
its colour. If that label is $e\in T$, then the labels $u,v$ are not paired
when that colour is omitted. By parity, $u$ pairs with a label
in $D$ and $v$ with one outside $D$, giving an incidence $(e,D)$.
For each of the six pairs $D$ meeting $T$ once, at least one of
the two paired labels lies in $T$. This gives six incidences, and
$D=L\setminus T$ gives two more. Selecting $L\setminus T$ with
$v$ instead of $u$ gives two further incidences, now with
$D=T\setminus\{e\}$. We obtain at least ten incidences, a contradiction.

We have excluded all cyclic cuts of size at most seven, as well as
$4$-cycles and $6$-cycles. Thus $G$ has girth at least eight.
\end{proof}

The following subdivision of $K_{3,3}$ arises in the analysis of
$8$-cycles in Lemma~\ref{jump}. We use the pairing identity in
Lemma~\ref{lem:sign} to exclude it.

\begin{lemma}\label{core}
The graph $G$ contains no subgraph obtained from $K_{3,3}$ by
subdividing each edge once.
\end{lemma}

\begin{proof}
Suppose that $G$ contains such a subdivision $K$. Index the vertices
in each class of $K_{3,3}$ by $0,1,2$. Label the vertex subdividing
the edge from $i$ in the first class to $j$ in the second by $3i+j$,
the entry in row $i$ and column $j$ of a $3\times3$ array. Give the
same label to the cut edge at this vertex and to the end of that edge in
$G-V(K)$. The nine ends outside $K$ are distinct, since any two
subdividing vertices are at distance at most four in $K$ and $G$
has girth at least eight.

In this proof, a \emph{triple} is a set of three labels that forms
neither a row nor a column. Write $abc$ for the triple $\{a,b,c\}$.
We also use $t$ for the three edges of $K_{3,3}$ corresponding to
a triple $t$. An \emph{exterior matching} at $t$ is a matching of
$G-V(K)$ that leaves precisely the vertices labelled by $t$
uncovered. Let $F_t$ be the number of such matchings.

Each exterior matching at $t$ extends to a perfect matching of $G$
in exactly two ways. Take the three cut edges labelled by $t$ and
orient the remaining six edges of $K_{3,3}$ so that every vertex
has indegree one. Match the subdividing vertex on each oriented
edge to its head. Every $3$-edge cut of $K_{3,3}$ isolates a vertex,
so $K_{3,3}\setminus t$ is connected with six vertices and six edges. The
edges off its unique cycle must point away from the cycle. The two
orientations of the cycle therefore give all possible extensions.

The complement of either extension is a Hamilton cycle. Deleting
its six cut edges leaves three paths of even length on each shore.
Two labels outside $t$ are paired on a shore if their vertices
are the ends of the same path there. We write $abcdef$ for the
pairing $ab,cd,ef$.

A \emph{relabelling} is a permutation of the nine labels
$0,\ldots,8$ induced by permuting the rows and columns of the
array, possibly followed by transposition of the array, denoted by $\tau$. Up to relabelling,
there are three types of triples. The entries of $013$ occupy three
corners of a rectangle. In $018$, two entries lie in one row and
the third lies in a different row and a third column. The entries
of $048$ lie in distinct rows and distinct columns. There are
$4\binom{3}{2}^2=36$ triples of the first type and $3!=6$ of the last.
Of the $\binom{9}{3}-6=78$ triples, the remaining $36$ are of type $018$.

For fixed $t$, the two orientations determine the two interior
entries in Table~\ref{tab:pairings}. Each pairing is given by the
three paths left in $K$ after deletion of the six edges matching the
subdividing vertices to the heads of the oriented edges.
For $048$, the graph $K_{3,3}\setminus t$ is a $6$-cycle and the edges of
$t$ join opposite vertices of this cycle. From the subdividing vertex of a
cycle edge, the path goes to its tail, crosses to the opposite
vertex along a subdivided edge of $t$ and ends on the outgoing
cycle edge there. Thus both orientations pair opposite edges of
the cycle, giving the same entry twice.

For a fixed exterior matching at $t$, the paths outside $K$ are
the same in both extensions. Its exterior pairing must therefore
have no pair in common with either interior pairing. A common
pair would close a cycle using only two of the six cut edges.
Conversely, two pairings of six labels with no common pair form a
single alternating cycle on the labels, since each component has
length at least four.
Thus the candidates in the last column of Table~\ref{tab:pairings}
are exactly the pairings avoiding every pair in the middle column
of the same row. The count for a candidate may be zero.

The six labels admit $5\cdot3=15$ pairings. For $013$ and $018$, the
two interior pairings have no common pair. Their union is a
$6$-cycle on the six labels. Colour the labels alternately around this
cycle. An exterior pair joining different colours must join
opposite labels, since consecutive labels are already paired
inside $K$. Each colour occurs three times, so an exterior pairing
uses either one or three opposite pairs. In the first case there
are three choices for the opposite pair, after which the two
remaining labels of each colour must be paired together. The
second case gives just one pairing. Thus there are four candidates
in each of these rows. For $048$, we need only avoid the three
pairs of a single interior pairing. A fixed label has four possible
partners. Among the remaining four labels, just one pair is
forbidden, leaving two ways to complete the pairing. This gives
eight candidates.

For each exterior pairing $p$, we count the exterior matchings at
$t$ that induce $p$. The subscripts $x$ and $d$ give the actual counts.
For $y,f,g$, we take the mean count over all $72$ relabellings,
applying each relabelling to both $t$ and $p$. Below we justify the common
value $x$ and distinguish the entry marked $d$ from its transpose.

\begin{table}[htbp]
\caption{Pairings of the six cut labels outside $t$. The interior
pairing records the end labels of the three complementary paths
in $K$, and the exterior pairing records those of the three paths in
$G-V(K)$. The middle column gives one entry for each extension
of a fixed exterior matching. The last column lists the candidates
compatible with both extensions, on two lines for $048$.}
\label{tab:pairings}
\centering
\begin{tabular*}{\columnwidth}{@{\extracolsep{\fill}}ccl@{}}
\toprule
$t$ & \textbf{Interior pairings} & \textbf{Exterior pairings}\\
\midrule
$013$ & $284567,254768$ & $245678_x,264857_x,274658_x,274856_y$\\
$018$ & $263745,273546$ & $234756_x,243657_x,253467_x,253647_d$\\
$048$ & $132657,132657$ & $123567_f,123756_g,152367_g,152736_g$\\
      &                 & $162537_g,162735_g,172356_g,172536_f$\\
\bottomrule
\end{tabular*}
\end{table}

Let $P(t,u)$ be the number of ordered pairs of edge-disjoint exterior
matchings at $t$ and $u$, respectively. Clearly, $P(t,u)=P(u,t)$.
Fix the first matching. A second matching exists precisely when $u$
meets each of the three complementary paths once. It is then unique.
Indeed, each path has odd order, and all labelled vertices belong to
the same colour class as its ends. Deleting any one of these vertices
leaves paths of even order. In particular, for disjoint $t,u$, a
pairing at $t$ contributes to $P(t,u)$ precisely when it pairs the
labels in $u$ with the three labels outside $t\cup u$.

We use this criterion first to compare the counts marked $x$. Write
$t/p$ for the entry at $t$ with exterior pairing $p$. For disjoint
$t,u$, write $t/p\sim u/q$ if $p$ and $q$ are the only pairings
contributing to $P(t,u)$ and $P(u,t)$, respectively. The two entries
then have equal counts. For instance, at $013$, only $245678$ pairs
$257$ with $468$. Applying the criterion gives
\[
 \begin{aligned}
014/263758&\sim257/081634\sim013/245678\\
           &\sim458/071623\sim026/153847.
\end{aligned}
\]
The middle entry is also linked to $468/021735$. Together with its
three neighbours, it represents the four orbits marked $x$.
We write the row permutation first and the column permutation
second, denote the identity by $1$ and compose from right to left.
Let $\alpha=(1,(01))\tau$ and $\beta=((12),(12))\tau$. They send
the middle entry to the first and last entries, respectively,
and generate all relabellings. Indeed, $(\alpha\beta)^3=((12),1)$,
and conjugating by $\alpha^2$ and $\alpha$ gives the other
required transpositions.
As relabelling preserves the links, all counts marked $x$ agree.

The transpose of $018/253647$ is $038/124567$. Denote its count by
$e$. Comparing $P(038,u)$ with $P(u,038)$ for $u=146,157$ shows
that the count at $038/124567$ equals the counts at its images under
$(1,(012))$ and $((12),(01))$, respectively. The other contributions
on each side are $0$ for $146$ and $2x$ for $157$. Together with
$((01),1)$, which fixes $038/124567$, these maps generate all row
and column permutations. Thus each of $d$ and $e$ is constant under
row and column permutations.

Each pairing at $048$ contributes to exactly one of
$P(048,123)=2x+d$ and $P(048,136)=2x+e$. Hence
\begin{equation}\label{eq:counts}
 \begin{aligned}
a&=F_{048}=F_{138}=4x+d+e,\\
b&=F_{038}=F_{148}=3x+e,\qquad
c=F_{018}=F_{348}=3x+d.
\end{aligned}
\end{equation}
Both $b$ and $c$ are positive. Otherwise, after deletion of the
corresponding triple, Hall's theorem gives a deficient set $X$ in
the originally smaller colour class of $G-V(K)$. Then $h(X)\le2$,
so $d(\langle X\rangle)\le6$. Since the opposite shore contains $K$,
Lemma~\ref{cuts} implies that $\langle X\rangle$ is a forest, and
\eqref{eq:forest} gives $|X|=1$. Its sole vertex is adjacent to all
three deleted vertices. Two of their labels lie in the same row or
column, giving a $6$-cycle.

We use the signs of the path bijections to bound $d+e$ from
below in terms of $x$. For a partition of the labels into triples
$t,u,v$, each pair counted by $P(t,u)$ extends uniquely to a
$3$-edge colouring of the exterior shore, including its pendant
edges. The three pairs of colours give path bijections $u\to v$,
$v\to t$ and $t\to u$, respectively. The product of their signs
is one. To see this, let $n$ be the size of each colour class of
$G$. In a $1$-factorisation of $G$, the three relative permutations
are $n$-cycles, since the union of any two factors is a Hamilton
cycle. Their signs multiply to one, so $n$ is odd. On the exterior
shore, the larger class has size $n-6$, and each colour occurs on
three labels. Thus~\eqref{eq:sign} gives $(-1)^{n-6-3}=1$.

Arrange the labels of each triple in the following partitions in
increasing order and carry these orders along under each relabelling. We average over
all $72$ relabellings and put $m=(d+e)/2$.
For the partition $(048,125,367)$, counting the
pairings between the other two triples first at $048$ and then at
$125$ gives $2g=y$. For $(048,123,567)$, the mean number of
colourings is $3g+f=2x+m$. The mean numbers of odd bijections at
the three triples are
$(2g,2x,2x)$, respectively. For $(013,268,457)$, the corresponding
means are $(y,2x,y)$. A colouring has either zero or two odd
bijections. In particular, if the second bijection is odd, so is
one of the others. Applying these observations to the two partitions
gives $2g+4x\le2(2x+m)$ and $2x\le2y$, respectively. Since $2g=y$,
we obtain
\begin{equation}\label{eq:mean}
 2m\ge y\ge x.
\end{equation}

To prove equality throughout~\eqref{eq:mean}, return to the actual
counts. Superpose an exterior matching at $048$ and one at $138$.
By bipartiteness, the alternating path from $0$ ends
at $1$ or $3$. Interchanging the matchings along this path gives
a pair at $148,038$ or $348,018$, respectively. The interchange
is reversible on its image. Thus $a^2\le b^2+c^2$, and
\eqref{eq:counts} and~\eqref{eq:mean} give
\[
 0\ge a^2-b^2-c^2=2x(2m-x)+2de\ge0.
\]
Hence $de=0$. As $bc>0$, we have $x>0$. It follows that $m=g=x/2$
and $f=y=x$.

The injection is therefore surjective. For distinct
$i,j\in\{0,\ldots,8\}$ on the same complementary path, write $ij$
for the subpath between them. We claim that no exterior matching
has $0,4$ on one complementary path, $1,3$ on another and $8$ on
the third, even if some of these labels are internal vertices.
Otherwise, assign the edges of the subpaths $04$ and $13$
alternately to two matchings, leaving
$1,4$ uncovered in the first and $0,3$ in the second. Deleting the
two subpaths and $8$ leaves paths of even order. Complete both
matchings with the same perfect matching of these paths. The resulting
pair at $148,038$ lies outside the image, since the alternating path
from $0$ ends at $4$.

Consider ordered pairs of triples with $t\cap u=\{i\}$. We choose
weights $w(t,u)$ so that the terms $w(t,u)P(t,u)$ cancel in pairs
when we interchange $t$ and $u$. Grouping the terms by the first
exterior matching will allow us to use the preceding restriction
to obtain a positive lower bound for the same sum.

The rows of Table~\ref{tab:weights} correspond to the choices of
$t$ with one distinguished label $i$, up to relabelling.
For $013$, the label $0$ shares a row with $1$ and a column
with $3$, and transposition interchanges $1$ and $3$. For $018$,
only $8$ shares neither a row nor a column with the other two
labels. Swapping the first two columns interchanges $0$ and $1$
and fixes $8$. For $048$, all three labels are equivalent.
This gives the five rows of the table.

Write $u=\{i,a,b\}$. In the complement of an exterior matching
at $t$, the vertex labelled $i$ is internal to one path, whereas
$a$ and $b$ label end vertices since they lie outside $t$. By the
criterion for $P(t,u)$, the matching contributes precisely when
$a$ and $b$ are ends of the other two paths, one on each.

For each $(t,i)$, there are $\binom{6}{2}=15$ unordered pairs
of labels outside $t$. We assign weight zero to any pair that
completes a row or column of the array, since it gives no triple
$u$. Table~\ref{tab:weights} specifies the nonzero weights.
We extend them by relabelling. This is well defined since each
relabelling fixing $t$ and $i$ preserves every weight column in
the corresponding row.

Any relabelling that sends $(u,i)$ to one of the five rows sends
$t\setminus\{i\}$ to a pair of weight $w(u,t)$ in that row.

\begin{table}[htbp]
\caption{Weights $w(t,u)$ for $t\cap u=\{i\}$. In row $(t,i)$,
$ab$ stands for $u=\{i,a,b\}$. For a contributing matching, $a,b$
are ends of distinct complementary paths. The column heading gives
the weight. Unlisted pairs have weight zero. A blank means that
no pair in that row has the indicated weight.}
\label{tab:weights}
\centering
\begin{tabular*}{\columnwidth}{@{\extracolsep{\fill}}cccccc@{}}
\toprule
$t$ & $i$ & $2$ & $1$ & $-1$ & $-2$\\
\midrule
$013$ & $0$ & $25,28,67,68$ & & & $57$\\
$013$ & $1$ & & $48,67$ & $45,56,57,58$ & $24,27$\\
$018$ & $0$ & & $35,37,57$ & $34,47,56$ & \\
$018$ & $8$ & & $23,24,35,45$ & & \\
$048$ & $0$ & $16,23$ & $17,25,35,67$ & $15,27,37,56$ &\\
\bottomrule
\end{tabular*}
\end{table}

For example, the entry $25$ in row $(013,0)$ gives $w(013,025)=2$.
The column permutation $(012)$ sends $(025,013)$ to $(013,124)$.
In row $(013,1)$, the entry $24$ has weight $-2$. In this way, each
listed pair gives an entry of opposite weight upon reversal, so
unlisted pairs also correspond to unlisted pairs. Thus
$w(u,t)=-w(t,u)$. Since $P(t,u)=P(u,t)$,
\begin{equation}\label{eq:weights}
 \sum_{|t\cap u|=1} w(t,u)P(t,u)=0.
\end{equation}

Fix a row $(t,i)$ and an exterior matching at $t$ with pairing
$p$. If the two paths avoiding $i$ have end pairs $ab$ and $cd$,
then the four choices for $u\setminus\{i\}$ are $ac,ad,bc,bd$.
Each choice giving a triple $u$ determines a unique second
matching. Thus the contribution of the fixed matching
to~\eqref{eq:weights} for this $i$ is the sum of the four weights
in row $(t,i)$ of Table~\ref{tab:weights}.

The pairing $p$ leaves open which path contains $i$. For fixed $t$,
$i$ and $p$, the sum depends only on this choice. Write
$(ab,cd,e)$ if $a,b$ lie on one path, $c,d$ on a second and $e$
on the third, allowing internal vertices. Any placement of $i$ that
forces $(48,57,0)$, $(05,23,7)$ or $(07,16,5)$ is impossible. In
each case, the first two pairs are the diagonals of a rectangle in
the array, and the last label lies in the unused row and column.
Each configuration is therefore
a relabelling of $(04,13,8)$. Table~\ref{tab:bounds} gives the
least sum over the remaining placements. This is a lower bound
even if some of these placements cannot occur.

\begin{table}[htbp]
\caption{Lower bounds on the sum of four weights. The rows are
those of Table~\ref{tab:weights}. For $1\le j\le8$, column $j$
uses the $j$th exterior pairing for $t$ in Table~\ref{tab:pairings},
read from left to right. For $048$, the second line gives columns
$5$ to $8$. A blank means there is no $j$th pairing. A zero means
the least sum over the remaining placements is zero.}
\label{tab:bounds}
\centering
\begin{tabular*}{\columnwidth}{@{\extracolsep{\fill}}ccrrrrrrrr@{}}
\toprule
$t$ & $i$ & $1$ & $2$ & $3$ & $4$ & $5$ & $6$ & $7$ & $8$\\
\midrule
$013$ & $0$ & $2$ & $4$ & $2$ & $2$ & & & &\\
$013$ & $1$ & $-1$ & $-2$ & $-1$ & $-2$ & & & &\\
$018$ & $0$ & $1$ & $-1$ & $0$ & $0$ & & & &\\
$018$ & $8$ & $1$ & $1$ & $0$ & $0$ & & & &\\
$048$ & $0$ & $-2$ & $2$ & $2$ & $2$ & $2$ & $2$ & $2$ & $-2$\\
\bottomrule
\end{tabular*}
\end{table}

In row $(018,0)$, column $1$ refers to $018/234756$. If $0$
lies on the path $23$, choosing one end of $47$ and one of $56$
gives $45,46,57,67$ with weights
$0,0,1,0$, respectively. If $0$ lies on $47$, the choices are
$25,26,35,36$, of which only $35$ has nonzero weight, again $1$.
Placing $0$ on $56$ gives the forbidden configuration $(05,23,7)$.
Thus the entry is $1$.

The mean contribution of a row over all relabellings is bounded
below by the sum of its entries, each weighted by the mean number of
exterior matchings inducing the corresponding pairing. For $013$, the
four mean counts are all $x$, since $y=x$, so the first two rows
give $10x$ and $-6x$, respectively.
For $018$, the lower bound in the fourth column is zero in both rows, and the
first three counts are $x$, giving $0$ and $2x$. For $048$, the
first and last columns have a mean count of $f$ and the other six have
a mean count of $g$, giving $-4f+12g$.

There are $36$ triples of each of the first two types and six
of the last. Counting the choices of the distinguished label
gives $36,72,72,36,18$ choices of $(t,i)$ in the five rows,
respectively. Hence~\eqref{eq:weights}, together with $f=x$ and
$g=x/2$, gives
\[
 0\ge36\cdot10x-72\cdot6x+72\cdot0+36\cdot2x
       +18(-4f+12g)=36x>0.\qedhere
\]
\end{proof}

We next use Hall's theorem to associate two cuts with an induced cycle.

\begin{lemma}\label{lem:hall}
Let $C$ be an induced $2\ell$-cycle in $G$ with $2\ell$ distinct
neighbours outside $C$. Let $D$ be obtained from $G$ by deleting
$C$ and its outside neighbours, with the bipartition inherited
from $G$. For a set $X$ in one colour class
of $D$, put $Z=N_D(X)$ and let $L$ be the set of the $\ell$ outside
neighbours of $C$ in the colour class opposite to $X$. Put
\[
 P=X\cup Z\cup L,\qquad Q=\overline{P\cup C}.
\]
One can choose an inclusion-minimal deficient set $X$ in each
colour class of $D$ so that the corresponding sets $P$ are disjoint.
For either choice, $|Z|=|X|-1$, each vertex of $Z$ has at least two
neighbours in $X$, and
\begin{equation}\label{eq:hall}
 d(P)=d(Q)=3\ell-3.
\end{equation}
All ends of $\partial(P)$ in $P$ lie in the colour class of $L$,
and all ends of $\partial(Q)$ in $Q$ lie in the other colour class.
\end{lemma}

\begin{proof}
A perfect matching of $D$, together with $\partial(C)$,
would be a perfect matching of $G$ whose complement has $C$ as a
component. This is impossible, since $G$ is 2FH and $C$ is not
spanning.

The two colour classes of $D$ have equal size. By Hall's theorem,
in either class we can choose an inclusion-minimal set $X$ such
that $|N_D(X)|<|X|$. Deleting any one vertex of
$X$ shows that $|Z|=|X|-1$ and that every vertex of $Z$ has at
least two neighbours in $X$. The vertices of the opposite class
outside $Z$ have all their neighbours in $D$ outside $X$ and
outnumber those possible neighbours. Choosing a minimal deficient
set among them gives a second choice of $X$, with the two sets
$X\cup Z$ disjoint. The corresponding sets $L$ lie in opposite
colour classes and avoid $V(D)$, so the two sets $P$ are disjoint.

For either choice, $N(X)\subseteq Z\cup L$, so all ends of $\partial(P)$ in $P$
lie in the colour class of $L$. The $\ell$ edges between $C$ and $P$
are precisely those joining $C$ to $L$. Hence all ends of
$\partial(Q)$ in $Q$ lie in the other colour class. The two colour
classes in each shore differ in size by $\ell-1$.
Equation~\eqref{eq:hall} now follows from~\eqref{eq:balance}.
\end{proof}

To compare the cut of a set $S$ with the cuts of the parts of
$\overline S$, we use the following condition. For $h\ge0$, we say
that $S$ satisfies $(E_h)$ if every partition $\overline S=P\sqcup Q$
into two possibly empty parts satisfies
\[
 d(S)\le\max\{d(P),d(Q)\}+h.
\]

\begin{lemma}\label{jump}
If $g(G)=8$, there is a set $S$ satisfying $(E_0)$ such that
$|S|\ge15$, $d(S)\le9$, $g(S)\ge10$ and $\overline S$ contains
a cycle.
\end{lemma}
\begin{proof}
Apply Lemma~\ref{lem:hall} to an $8$-cycle.
Let $R$ be either of the two minimal deficient
sets. Since $|L|=4$, we have $h(R)\le3$. Each vertex of $R$ has at
most two neighbours in $L$. If it has two, their neighbours on
the cycle must be opposite, since $G$ has girth eight. In particular,
$|R|\ge2$. If $h(R)<3$, then $d(\langle R\rangle)\le6$. The opposite
shore contains the $8$-cycle, so Lemma~\ref{cuts} implies that
$\langle R\rangle$ is a forest. Equation~\eqref{eq:forest} now gives
$h(R)\ge|R|+1$, a contradiction. Thus $h(R)=3$ and $L\subseteq N(R)$.

If $|R|=2$, the two vertices of $R$ share their sole neighbour in
$D$, and each is adjacent to the two members of $L$ corresponding
to one pair of opposite vertices on the cycle. Together with the
four vertices of their colour on the cycle, they are the branch
vertices of the subdivision excluded by Lemma~\ref{core}. Hence
$|R|\ge3$.

Among sets $X$ in either colour class with $|X|\ge3$ and $h(X)=3$,
choose one of minimum size for which at least three vertices of
the opposite class lie outside $N(X)$. Both deficient sets above
qualify, since the two choices of $P$ are disjoint. Write $x=|X|$
and assume that $X\subseteq A$. If $x=3$, then $\langle X\rangle$
is a forest, since every cycle in it would use at most three vertices
of $A$. This contradicts~\eqref{eq:forest}. If a vertex of $N(X)$
had only one neighbour in $X$, deleting that neighbour would give
a smaller admissible set or a set $X'$ with $|X'|\ge3$ and
$h(X')\le2$. In the latter case, $d(\langle X'\rangle)\le6$.
The opposite shore contains at least three vertices of $B$, each
with all three neighbours on that shore. Neither shore can be a
forest by~\eqref{eq:forest}, contrary to Lemma~\ref{cuts}.
Thus $3x\ge2(x+3)$, so
$x\ge6$.

Put $Y=B\setminus N(X)$. Since $N(Y)\subseteq A\setminus X$, we
have $h(Y)\le3$. The same cut and forest argument gives $h(Y)=3$.
Hence $N(Y)=A\setminus X$ and, by minimality, $|Y|\ge x$. At most one
vertex outside $\langle X\rangle$ has at least two neighbours in it.
Indeed, two such vertices would both lie in $A$. Moving them across
the cut would give a cut of size at most seven with both shores too
large to be forests. Adjoin this vertex to $\langle X\rangle$ if
it exists, and call the resulting set $S$. Then $|S|\ge15$,
$d(S)\le9$ and $|\overline S|\ge14$. In particular, $\overline S$
contains a cycle.

Suppose that $S$ contains an $8$-cycle $C$. Apply the same
construction to $C$, taking the two
disjoint choices with deficient sets $R\subseteq A$ and $R'\subseteq B$.
Let $L$ and $Z=N_D(R)$ correspond to $R$. Put
\[
 \begin{aligned}
 T&=X\cap R,\qquad W=X\cup R\cup(C\cap A),\\
 i&=|(C\cap A)\setminus X|\le1.
 \end{aligned}
\]
Since $|R|\ge x$ and $C$ meets $X$ but misses $R$, we have
$T\subsetneq R$. The minimality of $R$ gives $|N_D(T)|\ge|T|$.
Now $N(X)$ contains $C\cap B$ and at least $4-i$ vertices of $L$.
As $N_D(T)\subseteq Z\cap N(X)$, we obtain
\[
 \begin{aligned}
 |N(W)\setminus N(X)|&\le i+|Z|-|N_D(T)|\\
 &\le |W\setminus X|-1 .
 \end{aligned}
\]
Hence $h(W)\le2$. On the other hand, $R'$ avoids $C$, $L$ and $Z$.
As $N(X)$ contains at least seven vertices of $(C\cap B)\cup L$,
at least $x-(x+3-7)=4$ vertices of $R'$ lie outside $N(W)$.
The cut of $\langle W\rangle$ therefore has size at most six.
Neither shore can induce a forest. Indeed, $\langle W\rangle$
contains $X$, and the opposite shore contains at least four vertices
of $B$, each with all three neighbours on that shore. This contradicts
Lemma~\ref{cuts} and~\eqref{eq:forest}.

Finally, suppose that a partition $\overline S=P\sqcup Q$ violates
$(E_0)$. Both parts are nonempty. Since $d(P)+d(Q)\equiv d(S)\pmod2$,
we may assume $d(P)\le7$. Then $P$ induces a forest of order at most
five. If $d(S)\le8$, the same holds for $Q$, contrary to
$|\overline S|\ge14$. Hence $d(S)=9$ and $S=\langle X\rangle$.
The $p=e(P,S)$ ends in $P$ are distinct and independent. If $P$
has $c$ components, the other $|P|-p$ vertices cover its $|P|-c$
edges. Thus $3(|P|-p)\ge|P|-c$, and~\eqref{eq:forest} gives
$3p\le2d(P)-3c$. As $d(P)\le7$ and $p$ is an integer, this implies
$2p\le d(P)$, contrary to $d(Q)=d(S)+d(P)-2p<d(S)$.
\end{proof}

We now derive bounds on the order of an induced subgraph in terms
of its girth and the size of its cut. If a subset of $S$ contains
a mark of $S$, that vertex is also a
mark of the subset. Each mark of $S$ is incident with at least one
edge of $\partial(S)$ and has at most two neighbours in $I(S)$.
Since every edge of $\partial(I(S))$ joins $I(S)$ to a mark of $S$,
\begin{equation}\label{eq:interior}
 |I(S)|\ge|S|-d(S),\qquad d(I(S))\le2d(S).
\end{equation}
We \emph{prune} $S$ by repeatedly deleting a vertex of degree at most
one in the current induced subgraph until no such vertex remains.
Each deletion decreases the order by one and the cut size by at least
one. Let $u$ and $b$ be the numbers of vertices of degrees three and
two, respectively, in the remaining graph. Its order is $u+b$ and its
cut has size $b$. Comparing the difference between the order and the
cut size before and after pruning gives
\begin{equation}\label{eq:pruning}
 u\ge |S|-d(S),\qquad b\le d(S).
\end{equation}

Alon, Hoory and Linial~\cite{AHL} extended the Moore bound to
irregular graphs. Ajesh Babu and Radhakrishnan~\cite{ABR} gave a
proof based on the entropy of non-backtracking walks. The next
lemma allows short cycles in the pruned graph. We control their
effect by counting walks that visit few vertices of degree two.
We write $\E$ for expectation and $\id_{\mathcal A}$
for the indicator of an event $\mathcal A$.

\begin{lemma}\label{walk}
Let $q,k$ be positive integers, and suppose that the pruned graph
is nonempty. Put $D=3u+2b$ and $\rho=2b/D$. If every cycle of
length less than $2q$ in this graph contains at least $2k+1$
vertices of degree two, then for every integer $0\le j<k$,
\begin{equation}\label{eq:walk}
 u+2\ge 2^{q-j}(2+j-q\rho).
\end{equation}
If, in addition, $u>0$ and $q\rho\le k$, then
\begin{equation}\label{eq:moore}
 b\ge B_q(u):=\frac{3u}{2}
 \left(\frac{q}{\log_2(1+u/2)}-1\right).
\end{equation}
Under the original hypotheses, for any integers $j_0,\ldots,j_{q-1}$
satisfying $0\le j_i<k$ for $0\le i<q$, we also have
\begin{equation}\label{eq:weight}
 u+\frac b2\ge\sum_{i=0}^{q-1}2^{i-j_i}
 \bigl(2+j_i-(i+1)\rho\bigr).
\end{equation}
\end{lemma}

\begin{proof}
Choose one of the $D$ directed edges uniformly at random. At each
step, choose uniformly among the edges leaving the current vertex,
excluding the reverse of the edge just traversed. The transition
matrix is doubly stochastic, so the directed edge at each step is
uniformly distributed. For each integer $i\ge0$, let $H_i$ count
the departures from vertices of degree two in the next $i$ steps,
starting at the head of the initial edge. Then $\E H_i=i\rho$.
Conditional on the initial edge, a given continuation of length $i$
has probability $2^{H_i-i}$,
since there are two choices at each departure from a vertex of
degree three and one at each other departure.

Fix an undirected edge and consider its two orientations. For each
orientation, retain all continuations of lengths $0,\ldots,q-1$
that visit at most $k$ vertices of degree two, counting visits from
the head of the initial edge up to and including the last vertex.
The retained walks have distinct ends. Indeed, a repeated end would
give a cycle of length at most $2q-1$ containing at most $2k$ vertices
of degree two, contrary to the hypothesis.

The continuations form two rooted trees, one for each orientation.
Extend each retained continuation of length $q-1$ by
one more step, with no restriction on the degree of its new end.
Each branching vertex of the two trees corresponds to a vertex of
degree three in the graph, and the distinctness of the ends ensures
that each such vertex occurs at most once. The trees therefore have
at most $u+2$ leaves in total. In particular, at most $u+2$
continuations reach depth $q$. Weighting each such continuation
by the reciprocal of its conditional probability
and averaging over the initial edge gives
\[
 u+2\ge 2^{q+1}\E\big[2^{-H_q}\id_{\{H_q\le k\}}\big].
\]
For every nonnegative integer $h$ and every integer $0\le j<k$,
\begin{equation}\label{eq:linear}
 2^{-h}\id_{\{h\le k\}}\ge
 2^{-j}\bigl(1+(j-h)/2\bigr).
\end{equation}
Indeed, the right-hand side is the line through the values of
$2^{-h}$ at $j$ and $j+1$. Convexity gives the bound at every integer
$h\le k$, and the line is nonpositive for $h>k$. Taking expectations
with $h=H_q$ proves~\eqref{eq:walk}. If $q\rho\le k$, choose an
integer $0\le j<k$ such that $j\le q\rho\le j+1$. At $q\rho$, the
line lies on or above the graph of $2^{-h}$. Hence
$u+2\ge2^{1+q(1-\rho)}$, which
gives~\eqref{eq:moore}.

We also need a weighted count of the ends at depths $0,\ldots,q-1$.
Give vertices of degree three weight one and vertices of degree two
weight $1/2$. For a continuation of length $i$, this extra factor
at its end changes $2^{-H_i}$ to $2^{-H_{i+1}}$, counting the end
among the visits to vertices of degree two. Since the ends are
distinct, applying~\eqref{eq:linear} with integers $0\le j_i<k$ gives
\[
 \begin{aligned}
 u+\frac b2
 &\ge\sum_{i=0}^{q-1}2^{i+1}
 \E\big[2^{-H_{i+1}}\id_{\{H_{i+1}\le k\}}\big]\\
 &\ge\sum_{i=0}^{q-1}2^{i-j_i}
 \bigl(2+j_i-(i+1)\rho\bigr).
\end{aligned}
\]
This proves~\eqref{eq:weight}.
If the girth is at least $2q$, the hypothesis on short cycles is
vacuous and we may take $k>q$ throughout.
\end{proof}

Several estimates below follow from concavity and bounds at the
endpoints of an interval. The function $B_q$ is concave on
$(0,\infty)$, since
\[
 \frac{x}{\ln(1+x)}=\int_0^1(1+x)^t\,dt .
\]
Thus, to bound $B_q$ below by an affine function on an interval,
it suffices to check the endpoints. For $u>0$, the inequality
$B_q(u)>b$ is equivalent to
\begin{equation}\label{eq:power}
 (1+u/2)^{3u+2b}<2^{3qu}.
\end{equation}
For fixed $u>0$ and fixed indices $j,j_0,\ldots,j_{q-1}$ as in
Lemma~\ref{walk}, increasing $b$ increases $\rho$ and weakens
both~\eqref{eq:walk} and~\eqref{eq:weight}. Thus we may replace
$b$ by an upper bound $M=\alpha+\gamma u$. For example,
\eqref{eq:walk} then requires
\[
 2^{q-j}\bigl((2+j)(3u+2M)-2qM\bigr)-(u+2)(3u+2M)\le0.
\]
In the applications below, $\gamma\ge-1$, so the left-hand side is
concave in $u$. For~\eqref{eq:weight}, the corresponding quadratic
has leading coefficient $-(1+\gamma/2)(3+2\gamma)$. In either case,
strict positivity at both endpoints excludes the whole interval.

We apply Lemma~\ref{walk} first to induced subgraphs of girth at
least ten.

\begin{lemma}\label{lem:small-order}
Let $S\subseteq V(G)$ with $g(S)\ge10$, $m=|S|<41$ and $f=d(S)\le12$.
Then $m\le s_f$, where
\begin{equation}\label{eq:ten}
 s_f=
 \begin{cases}
  \max\{0,f-2\} &\text{if } f<10,\\
  f             &\text{if } f\in\{10,11\},\\
  14            &\text{if } f=12.
 \end{cases}
\end{equation}
\end{lemma}

\begin{proof}
For a forest, this follows from~\eqref{eq:forest}. Otherwise, pruning
leaves a nonempty graph with $b\le\min\{12,40-u\}$. Take $q=5$ and
$(j_0,\ldots,j_4)=(0,0,0,0,1)$ in~\eqref{eq:weight}. This gives
$u+b/2\ge54-89\rho$. The bounds $b\le12$ on $[26,28]$ and $b\le40-u$
on $[28,40]$ give concave quadratics, each positive at both
endpoints. Thus $26\le u\le40$ is impossible. Since
$B_5(4),B_5(26)>12$, concavity and~\eqref{eq:moore} exclude
$4\le u\le26$. The degree sum $3u+2b$ is even, so $u$ is either
zero or two. If $u=2$, then $b\ge B_5(2)=12$ and hence $f=12$.
The claim follows from $m\le u+f$ in~\eqref{eq:pruning} and the
fact that $m\ge10$ whenever $S$ contains a cycle.
\end{proof}

We next use these order bounds to choose a shore. Fix a set
$W\subseteq V(G)$, a positive integer $n$ and nonnegative integers
$B,h$. A subset $L$ of $W$ is
\emph{large} if $|L|\ge n$ and $d(L)\le B$. We say that $H$ is
\emph{selected} at $(n,B,h)$ within $W$ if it has minimum order
among the large subsets of $W$ satisfying $(E_h)$.

\begin{lemma}\label{selection}
Let $H$ be selected at $(n,B,h)$ within $W$. If $L$ is a proper large subset
of $H$, then $d(L)>d(H)$ and there is a nonempty set
$J\subseteq H\setminus L$ such that
\[
 d(J)<d(L)\quad\text{and}\quad d(L\cup J)<d(L).
\]
If every large set has order at least $2n-1$, then any two large
subsets of $H$ intersect.
\end{lemma}
\begin{proof}
For any two vertex sets $X,Y$, counting the edges between the four
sets determined by membership in $X$ and $Y$ gives
\begin{equation}\label{eq:cut}
 \begin{aligned}
 d(X\cap Y)+d(X\cup Y)&\le d(X)+d(Y),\\
 d(X\setminus Y)+d(Y\setminus X)&\le d(X)+d(Y).
 \end{aligned}
\end{equation}
By the choice of $H$, the set $L$ fails $(E_h)$. Choose a partition
$\overline L=P\sqcup Q$ with $d(P),d(Q)<d(L)-h$. The sets
$P\setminus H$ and $Q\setminus H$ partition $\overline H$. Since
$H$ satisfies $(E_h)$, we may assume $d(Q\setminus H)\ge d(H)-h$.
Put $J=P\cap H$. Applying the first inequality in~\eqref{eq:cut}
to $P,H$ and the second to $Q,H$ gives
\[
 \begin{aligned}
 d(J)+d(Q\setminus H)&\le d(P)+d(H),\\
 d(L\cup J)+d(Q\setminus H)&\le d(Q)+d(H).
 \end{aligned}
\]
Thus $d(J),d(L\cup J)<d(L)$. In particular, $J\ne\varnothing$
and $L\cup J$ is large. Repeating this enlargement until we reach
$H$ gives $d(L)>d(H)$.

For the last assertion, suppose that $H$ contains two disjoint large
sets $L,T$. Choose such a pair minimising $d(L)+d(T)$, with
$d(L)\le d(T)$. The set $J$ just found has order less than $n$,
since otherwise $L,J$ would be two disjoint large sets with a smaller
cut sum. Now $(L\cup J)\setminus T$ contains $L$, and
$T\setminus(L\cup J)$ has order at least $(2n-1)-(n-1)=n$,
since $|T|\ge2n-1$ and $L\cap T=\varnothing$.
By the second inequality in~\eqref{eq:cut}, the sum of their cut
sizes is at most $d(L\cup J)+d(T)<d(L)+d(T)$. We can therefore
replace $L$ by the first set or $T$ by the second to obtain a
pair of disjoint large sets with a smaller cut sum, a contradiction.
\end{proof}

\section{Induced subgraphs of large girth}\label{sec:girth}

We first find an induced subgraph of girth at least sixteen.
We then study the short cycles that remain after we delete the marks
and obtain the initial set for the proof of Theorem~\ref{main}.

\begin{proposition}\label{both}
There is a set $Y\subseteq V(G)$ such that $|Y|\ge144$, $d(Y)\le38$
and $g(Y)\ge16$.
\end{proposition}
\begin{proof}
We first choose a set $U$ of girth at least ten. If $g(G)\ge12$,
take $U=V(G)$. If $g(G)=8$, select $U$ at $(15,12,0)$ within
the set given by Lemma~\ref{jump}.

Suppose that $g(G)=10$. Apply Lemma~\ref{lem:hall} to a shortest
cycle $C$. Each
vertex of $X$ has at most one neighbour in $L$, since two such
neighbours would give a cycle of length at most eight. Thus every
vertex of $X$ has at least two neighbours in $Z$, and every vertex
of $Z$ has at least two in $X$. Each of the two sets $X\cup Z$
therefore contains a cycle and has order at least ten. Adding the
corresponding five vertices of $L$ gives two disjoint sets of order
at least fifteen, each with cut size twelve by~\eqref{eq:hall}.
Choose a minimum cut among those with at least fifteen vertices on
each shore. By Lemma~\ref{lem:small-order}, both shores have order
at least $41$.
Each shore satisfies $(E_0)$, since in any partition of the opposite
shore at least one part has order at least fifteen and its cut is
therefore at least as large as the chosen cut. Select $U$ at $(15,12,0)$
within either shore.

In all three cases $U$ satisfies $(E_0)$, $g(U)\ge10$ and $t=d(U)\le12$.
Also, $|U|\ge15$ even when $U=V(G)$, since the vertices of a shortest
cycle of length at least twelve have distinct outside neighbours. Thus
\eqref{eq:ten} gives $|U|\ge41$. Unless $U=V(G)$, both shores contain cycles,
so $t\ge8$. For $T\subsetneq U$ with $0<|T|\le|U|-15$, we have
\begin{equation}\label{eq:strict}
 2e(T,\overline U)<d(T),
\end{equation}
since $d(U\setminus T)=d(U)+d(T)-2e(T,\overline U)>d(U)$.
The strict inequality follows from Lemma~\ref{selection} if
$d(U\setminus T)\le12$ and $U\ne V(G)$, and from connectedness
if $U=V(G)$. Let $\mathcal{M}=U\setminus I(U)$ be the set of marks
of $U$. Applying
\eqref{eq:strict} to a single vertex, the ends of an edge and the
four vertices of a claw, respectively, shows that each mark has
degree two in $U$, that $\mathcal{M}$ is independent and that no vertex of
$U$ has three neighbours in $\mathcal{M}$. In particular, $|\mathcal{M}|=t$.

Call a $10$-cycle in $U$ \emph{light} if it contains at most two marks
of each colour.

\begin{claim}\label{cl:cycles}
Among the $10$-cycles in $U$ whose marks all lie in a prescribed
set of $s$ marks, at most $\lfloor(s-1)^2/4\rfloor$ are not light.
\end{claim}

\begin{proof}[Proof of Claim~\ref{cl:cycles}]
Form an auxiliary graph on $\mathcal{M}$ by joining marks at distance two in
$U$. Its maximum degree is at most two, since each mark has degree
two in $U$ and no vertex has three marked neighbours. A cycle in
the auxiliary graph would give a cycle in $U$ alternating between
marks and their common neighbours. Its vertex set $T$ would have
order at most $2t\le24<|U|-15$ and would satisfy
$2e(T,\overline U)\ge|T|\ge d(T)$, contrary to~\eqref{eq:strict}.
Thus the auxiliary graph is a disjoint union of paths.

Give the paths induced by the $s$ chosen marks a proper $2$-colouring.
By interchanging the colours on paths of odd order, we can make the
sizes of the two colour classes differ by at most one. Consider a
$10$-cycle that is not light and whose marks all belong to the
prescribed set. Among three marks in the same colour class of
$G$, two receive the same auxiliary colour. Their distance on the
cycle is even and cannot be two, so it is four. These two marks
determine the cycle. The path of length four between them is unique
by the girth bound. Both ends have degree two in $U$, so the path
extends uniquely by one edge at each end. Two $10$-cycles containing
the resulting path of length six would give two different paths of
length four between its ends, again contradicting the girth bound.
The number of $10$-cycles in question is therefore at most
\begin{equation}\label{eq:cycles}
 \binom{\lfloor s/2\rfloor}{2}+\binom{\lceil s/2\rceil}{2}
 =\lfloor(s-1)^2/4\rfloor .\qedhere
\end{equation}
\end{proof}

\begin{claim}\label{cl:light}
If $U$ contains a light $10$-cycle, then there is a set $K\subseteq U$
satisfying $(E_1)$ with $|K|\ge40$, $d(K)\le13$ and $g(K)\ge12$.
\end{claim}

\begin{proof}[Proof of Claim~\ref{cl:light}]
Since $U$ contains a $10$-cycle, $g(G)\le10$. Whether $g(G)=8$
or $g(G)=10$, we chose $U$ within a proper subset of $V(G)$,
so $8\le t\le12$.

For every $L\subseteq U$ with $|L|\ge15$ and $a=d(L)\le12$, we have
\begin{equation}\label{eq:large}
 |L|\ge41,\qquad |U\setminus L|\le b_a-b_t,
 \qquad (b_8,\ldots,b_{12})=(0,5,12,19,30).
\end{equation}
The first bound follows from~\eqref{eq:ten}. We prove the second by
induction on $a$. It holds with equality for $L=U$. If $L\ne U$,
then $a>t$ and Lemma~\ref{selection} gives a nonempty
$J_0\subseteq U\setminus L$ with $f=d(J_0)<a$ and $j=d(L\cup J_0)<a$.
Let $W$ be the set within which $U$ was selected. Since $g(W)\ge10$,
every large subset of $W$ has order at least $41$ by~\eqref{eq:ten}.
Thus Lemma~\ref{selection} rules out two disjoint large subsets
of $U$, so $|J_0|<15$. By
\eqref{eq:ten}, $|J_0|\le s_f\le b_a-b_j$. For the last inequality,
use $f<a$ and observe that $f$ is odd if $j=a-1$, since
$j=a+f-2e(L,J_0)$. The induction hypothesis applied to $L\cup J_0$
now gives the bound.

Fix a light $10$-cycle $C$. A chord or a vertex outside the cycle
adjacent to two vertices of $C$ would give a cycle of length at most seven in $G$, contrary
to Lemma~\ref{cuts}. For either choice of $P=X\cup Z\cup L$ in
Lemma~\ref{lem:hall}, put
\[
 E=(C\cup P)\cap U,\qquad J=U\setminus E,\qquad
 F=P\setminus U,\qquad F'=\overline U\setminus F.
\]
By~\eqref{eq:hall}, $d(C\cup P)=12$. Counting edges between these
four sets gives
\begin{equation}\label{eq:EJ}
 d(E)=12+2e(E,F)-d(F),\qquad d(J)=t+12-d(F)-2e(E,F').
\end{equation}
Since $C$ is light, at most two of the five vertices of $C$ adjacent
to $L$ are marks. Hence $|L\cap U|\ge3$ and $|E|\ge13$. Whenever
$C\subseteq A\subseteq E$ and $|A|\le14$, we have $d(A)\ge|A|$.
Indeed, consider a path with distinct ends on $C$ and with all its
internal vertices in $A\setminus C$. If it has at least one internal
vertex, its ends must have the same colour. The shorter arc of $C$ between them has length
at most four, so the path needs at least five internal vertices.
Thus $C$ is the only cycle in $A$, giving the asserted cut bound.

Apply $(E_0)$ to the partition $\overline U=F\sqcup F'$. Since
$d(F')=t+d(F)-2e(U,F)$, we have $d(F)\ge\min\{t,2e(U,F)\}$. The two
choices of $F$ are disjoint, so one satisfies $2e(U,F)\le t$.
For this choice,~\eqref{eq:EJ} gives $d(E)\le12$. The preceding
observation rules out $13\le|E|\le14$, and~\eqref{eq:large} then
gives $|E|\ge41$. At most five edges join $C$ to $E\setminus C$,
so $|E\setminus C|\ge31$ and
$d(E\setminus C)=d(E)-10+2e(C,E\setminus C)\le12$.

By~\eqref{eq:large}, the complement of $E\setminus C$ in $U$ has
order at most $30$. For the other choice of $P$, the corresponding
set $J$ contains $E\setminus C$ from the first choice. Thus
$13\le|E|\le30$. As above, this implies
$d(E)>12$. By~\eqref{eq:EJ}, $d(F)<2e(E,F)\le2e(U,F)$, so
$d(F)\ge t$ and $d(J)\le12$. Applying~\eqref{eq:large} to $J$ gives
$13\le b_{d(J)}-b_t$. Hence $d(J)\ge11$ and $t\le10$. The second
identity in~\eqref{eq:EJ} now gives $e(E,F')=0$, and consequently
\[
 |J\cap \mathcal{M}|=\tfrac12\bigl(t+d(J)-d(E)\bigr)\le4.
\]
By the construction of $P$, the edges from $E$ to $J$ all leave
$E$ at vertices of the same colour. Exactly five of these edges
leave $C$, since $e(E,F')=0$.

We claim that the ends in $E$ are distinct. A repeated end $x$ must
belong to $L$, since each vertex of $Z$ has at least two neighbours
in $X$ and every vertex of $C$ has two neighbours on $C$. Put
$O=E\setminus(C\cup\{x\})$. At least seven edges join $C\cup\{x\}$
to $J$. Since $d(C\cup\{x\})=11$, we obtain
\[
 d(U\setminus O)\le12+11-2\cdot7=9.
\]
By Lemma~\ref{selection}, $8\le t<d(U\setminus O)\le9$. Thus $t=8$,
$|O|\le5$ by~\eqref{eq:large}, and
$d(O)-2|O\cap \mathcal{M}|=d(U\setminus O)-t=1$. Each component of $O$
contributes positively to this difference by~\eqref{eq:strict}, so
$O$ is connected. It contains two vertices of $L$ whose distance
in $O$ is at least four by the girth bound. Thus $O$ is a path on
five vertices, with $d(O)=7$ and three independent marks. These
must be the first, third and fifth vertices. The second vertex has
no neighbour in $J$ by its colour and none on $C$ by the choice of $L$.
It cannot be adjacent to $x$, which already has three neighbours in $C\cup J$.
The second vertex must therefore also be marked, a contradiction.

Choose $V\subseteq U$ of minimum order subject to $|V|\ge15$,
$d(V)\le12$, $|V\cap \mathcal{M}|\le4$ and the requirement that the edges from
$V$ to $U\setminus V$ have distinct ends of one colour in
$U\setminus V$. The set $J$ just constructed for each light $10$-cycle
satisfies these conditions. Suppose that $V$ contains a light
$10$-cycle $C$. For the corresponding $J$, put
$A=V\setminus J$, $D=J\setminus V$ and $T=V\cap J$. By minimality,
$|V|\le|J|$. In the second inequality of~\eqref{eq:cut} for $V,J$,
each edge from $T$ to $\overline U$ is counted twice on the right
and does not occur on the left. Since $C\subseteq A$ and
$|U\setminus V|\le30$ by~\eqref{eq:large}, we obtain
\[
 10\le|A|\le|D|\le30,\qquad d(A)+d(D)+2|T\cap \mathcal{M}|\le24 .
\]
At least one of $d(A),d(D)$ is at most twelve. Thus $|A|\le14$
by~\eqref{eq:ten}, and $d(A)\ge|A|$ because $C\subseteq A\subseteq E$.
If $d(D)<|A|$, then $d(D)\le11$ by the cut sum, contrary to
$|A|\le|D|\le s_{d(D)}\le d(D)$. Writing $|A|=10+r$, we conclude
that $r+|T\cap \mathcal{M}|\le2$.

The ends outside $V$ and those outside $J$ specified in the choice
of these sets have the same colour. Otherwise every vertex of
$L\cap U$ would have to lie in $V$ because it has a neighbour on
$C\subseteq V$. All these vertices would then lie in $A$, giving
$r\ge3$. Call the common colour zero. The edges from $T$ to
$U\setminus T$ again have distinct ends of colour zero in
$U\setminus T$. Since $|T|\ge41-12$ and $T\subsetneq V$, the
minimality of $V$ gives $d(T)>12$.

Let $y$ and $x$ denote the numbers of vertices of $A$ of colour zero and of
the other colour, respectively. Let $s$ be the number of marks
of $U$ in $A$ that have colour zero. The edges from $A$ to $T$ leave $A$
at vertices of colour zero, and those from $A$ to $U\setminus V$ leave $A$ at
vertices of the other colour. Counting degrees in $A$ therefore gives
\[
 d(T)-d(V)=3(y-x)-2s>0.
\]
Since $C$ has five vertices of each colour and $r\le2$, the
inequality $y>x$ forces all $r$ vertices of $A\setminus C$ to
have colour zero. None has a neighbour in $U\setminus V$, and each has at
most one neighbour in each of $C$ and $T$, so each is marked.
Thus $s\ge r$ and $d(T)\le12+r$. The number $m$ of edges leaving
$T$ at vertices of colour zero is at most $|T\cap \mathcal{M}|$. Hence
$12<d(T)+m\le14$, whereas~\eqref{eq:balance} gives $3\mid d(T)+m$.

Thus $V$ contains no light $10$-cycle. By Claim~\ref{cl:cycles} with
$s=|V\cap \mathcal{M}|\le4$, at most two $10$-cycles remain in $V$. Each
contains at least three of these marks, so if any cycles remain, they have
a common mark $w$. In this case, put $K=V\setminus\{w\}$, and
otherwise put $K=V$. Since $w$ has degree two in $V$ whenever it
is deleted, we have $g(K)\ge12$, $|K|\ge40$ and $d(K)\le13$.

We still have to verify $(E_1)$ for $K$. For $R\subseteq U\setminus V$
with $f=d(R)\le11$, put $p=e(R,V)$. We claim that $2p-f\le1$, and
that $2p\le f$ if $f\le8$. The bounds are immediate for $R=\varnothing$.
If $R$ is a nonempty forest, the $p$ ends in $R$ are distinct and
independent, so $3p\le2f-3$ as in Lemma~\ref{jump}. The two bounds
follow by integrality. If $R$ contains a cycle, then $|R|\le30$
by~\eqref{eq:large}, and~\eqref{eq:ten} gives $|R|\le f\in\{10,11\}$.
Since $|R|$ and $f$ have the same parity, $|R|=f$. The $10$-cycle
in $R$ has five vertices of each colour, so $p\le f-5$.

Suppose that a partition of $\overline K$ violates $(E_1)$. Choose
a part $F$ for which $Q=F\setminus U$ satisfies $2e(Q,U)\le t$.
As before, $(E_0)$ for $U$ gives $d(Q)\ge2e(Q,U)$. Put $Y=F\cap U$.
Since $d(F)=d(Y)+d(Q)-2e(Q,Y)$ and both parts of the partition
have cut size at most $d(K)-2$, we obtain
\[
 \begin{aligned}
 d(Y)+2e(Q,K)&\le d(F)\le11,\\
 2e(Y,K)-d(Y)&\ge2e(F,K)-d(F)\ge2,
 \end{aligned}
\]
where the last inequality uses
$d(\overline K\setminus F)=d(K)+d(F)-2e(F,K)$.
Put $R=Y\setminus V$ and $\varepsilon=|Y\cap V|\le1$.
If $Y$ contains the deleted mark $w$, both neighbours of $w$ in
$U$ lie on a $10$-cycle in $V$ and hence belong to $K$. Thus
$d(R)=d(Y)-3\varepsilon\le11-3\varepsilon$. The bounds for $R$
now give the contradiction
\[
 2\le2e(Y,K)-d(Y)=2e(R,V)-d(R)+\varepsilon\le1.\qedhere
\]
\end{proof}

If $U$ contains no light $10$-cycle, put $K=U$ and $h=0$.
Otherwise take $K$ as in Claim~\ref{cl:light} and put $h=1$.
In either case $K$ satisfies $(E_h)$. When $h=0$, every $10$-cycle
in $K$ contains at least three marks of one colour. When $h=1$,
there is no $10$-cycle in $K$. Put $B=18+h$.

\begin{claim}\label{cl:smallsets}
Let $T\subseteq K$ with $|T|<82$ and $f=d(T)\le B$. Then
\begin{equation}\label{eq:smallsets}
 |T|\le
 \begin{cases}
  16    &\text{if } f\le12+2h,\\
  23-4h &\text{if } 12+2h<f\le15+2h,\\
  29    &\text{if } 15+2h<f\le17+h,\\
  32    &\text{if } 17+h<f\le18+h.
 \end{cases}
\end{equation}
Moreover, if $h=0$, $f\le15$ and $T$ contains at most four marks
of $K$, then $|T|\le19$.
\end{claim}

\begin{proof}[Proof of Claim~\ref{cl:smallsets}]
Consider a nonempty graph obtained by pruning a subset of $K$.
Let $u$ and $b$ denote the numbers of vertices of degrees three and two,
respectively, and let $N$ denote the number of $10$-cycles. Each vertex of
degree two is incident with exactly one edge leaving the pruned
graph, so its cut has size $b$. As in Lemma~\ref{walk}, put
$D=3u+2b$ and $\rho=2b/D$. Since $D$ is twice the number of
edges, $u$ is even.

Count paths of lengths one, three and five from one colour class
to the other. By the girth bound, two distinct such paths with
the same ends both have length five and together form a $10$-cycle.
If $r\ge1$ paths have the same ends, the excess $r-1$ is at most
$\binom r2$. Each $10$-cycle accounts for five such pairs of paths,
one for each pair of antipodal vertices. Since there are at most
$(u+b)^2/4$ pairs of vertices in opposite classes, the number of
paths is at most $(u+b)^2/4+5N$.

For a lower bound, choose an edge uniformly at random and direct it
from the first class to the second. For $i\in\{0,1,2\}$, the next
$2i$ non-backtracking steps include $i$ departures from each class.
At each step the directed edge is uniformly distributed among those
with the prescribed direction between the classes, so
$\E H_{2i}=2i\rho$. Every such walk is a path by the girth bound.
For nonnegative integers $j_0,j_1,j_2$, applying~\eqref{eq:linear}
with $k>\max\{4,j_0,j_1,j_2\}$ gives
\[
 \frac{(u+b)^2}4+5N\ge
 \frac D2\sum_{i=0}^2 2^{2i-j_i}(1+j_i/2-i\rho).
\]
The respective bounds for $(j_0,j_1,j_2)=(0,0,0)$, $(0,0,1)$ and
$(0,1,2)$ give
\begin{equation}\label{eq:paths}
 (u+b)^2+20N\ge\max\{126(u+b)-186b,\ 102u-12b,\ 72u+8b\}.
\end{equation}
For $h=0$, apply~\eqref{eq:paths} first to $U$ itself. Since
$b=t\le12$ and $N\le30$ by~\eqref{eq:cycles}, the first term
excludes $41\le|U|\le96$. Hence $|U|\ge97$ and~\eqref{eq:strict}
applies to the graph left after pruning $T$, provided it is nonempty.
If it contains $s$ marks of $U$, then $2s<b$ and~\eqref{eq:cycles}
gives $N\le\lfloor(s-1)^2/4\rfloor$. For $h=1$, we have $N=0$.

If pruning $T$ leaves no vertices, $|T|\le f$ suffices. Otherwise
\eqref{eq:pruning} gives $b\le f$ and $|T|\le u+f$. The bounds
on $b$ in Table~\ref{tab:paths} follow from the right endpoints
of the intervals in~\eqref{eq:smallsets}.

For $h=1$ the four bounds on $b$ are $14,17,18,19$, all with
$N=0$. These give the first four columns. For $h=0$ we use the
bounds $15,17,18$ on $f$. If $b\le15$, then $2s<b$ gives $s\le7$
and hence $N\le9$. Both $b\le17$ and $b\le18$ give $s\le8$ and
$N\le12$. This gives the last three columns. We shall deduce the
bound for $f\le12$ from that for $f\le15$.

In all cases $u+b\le |T|\le81$. The first term
in~\eqref{eq:paths} excludes $44\le u+b\le81$, using $b\le19$ and
$N=0$ for $h=1$, and $b\le18$ and $N\le12$ for $h=0$. Thus
$u+b\le43$ and $u\le42$ by parity.

\begin{table}[htbp]
\caption{Excluded values of $u$ after pruning $T$. In each column
the first two entries bound the number $b$ of vertices of degree
two and the number $N$ of $10$-cycles from above. If the last
entry is $u_0$, then~\eqref{eq:paths} excludes every even $u$ with
$u_0\le u\le42$. Thus at most $u_0-2$ vertices have degree three.}
\label{tab:paths}
\centering
\begin{tabular*}{\columnwidth}{@{\extracolsep{\fill}}crrrrrrr@{}}
\toprule
$b\le$ & $14$ & $17$ & $18$ & $19$ & $15$ & $17$ & $18$\\
$N\le$ & $0$ & $0$ & $0$ & $0$ & $9$ & $12$ & $12$\\
\midrule
$u\ge$ & $4$ & $6$ & $12$ & $14$ & $10$ & $14$ & $16$\\
\bottomrule
\end{tabular*}
\end{table}

Let $u_0$ be the last entry in a column. For even $u$ from $u_0$ to
$42$, the second term on the right of~\eqref{eq:paths} exceeds
$(u+b)^2+20N$ in the last five columns. In the first two columns,
the third term does so for $u\le12$ and the second for $u\ge14$. In
each range the difference is nonincreasing in $b$ and $N$ and
concave in $u$. Thus its minimum occurs at the upper bounds on $b$
and $N$ and at one endpoint of the interval for $u$.

For instance, in the fifth column the difference at $b=15$ and
$N=9$ is $102u-12\cdot15-(u+15)^2-20\cdot9$. It is $35$ at
$u=10$ and $675$ at $u=42$, so $u\le8$. The minima obtained in
this way in the seven columns are $76,39,108,111,35,23,20$,
respectively.

For $h=1$ the first four columns give $u\le2,4,10,12$,
respectively. In the second column the pruned graph has girth
at least twelve. If $u=4$, then $b\le17$ gives $\rho\le17/23$,
so~\eqref{eq:walk} with $q=6$ and $j=4$ gives
$6\ge4(6-6\rho)\ge144/23>6$. Thus $u\le2$ in this column as well.
Adding the respective bounds on $f$ gives upper bounds
$16,19,28,31$ on $|T|$, as required in~\eqref{eq:smallsets}.

For $h=0$ the last three columns give $u\le8,12,14$ and hence
$|T|\le23,29,32$, respectively. If $f\le12$, the bound
$|T|\le23<41$ implies $|T|\le s_f\le14$ by~\eqref{eq:ten}.
Finally, if $f\le15$ and $T$ contains at most four marks of $U$,
then $N\le2$ by~\eqref{eq:cycles}. Repeating the calculation for
the second column with $b\le15$ and $N\le2$ excludes all even $u$
from $6$ to $42$. Hence $|T|\le4+15=19$.
\end{proof}

Every $10$-cycle in $K$ contains a mark of $K$, so $I(K)$ contains
no $10$-cycle. We now seek a subset of $K$ whose interior also
contains no cycle of length twelve or fourteen.

\begin{claim}\label{cl:shore}
Let $C$ be a $2\ell$-cycle in $I(K)$ with $\ell\in\{6,7\}$. Suppose
$C\subseteq A\subseteq K$ and the neighbours of $C$ in $A\setminus C$
are precisely the $\ell$ outside neighbours of one colour. Denote this
set by $L$. Put $S=A\setminus(C\cup L)$ and $j=|S|$. For $j\le11$ we have
\begin{equation}\label{eq:A}
 d(A)\ge
 \begin{cases}
  3\ell+j &\text{if } 0\le j\le2,\\
  3\ell   &\text{if } 3\le j\le10,\\
  3\ell-1 &\text{if } j=11.
 \end{cases}
\end{equation}
\end{claim}

\begin{proof}[Proof of Claim~\ref{cl:shore}]
Since $C\subseteq I(K)$, all its neighbours lie in $K$. A chord
or a common neighbour outside $C$ would give a cycle in $K$ of
length at most $\ell+2\le9$. Thus $C$ is induced and has $2\ell$
distinct neighbours outside $C$.
The $p=e(S,L)$ edges between $S$ and $L$ have distinct ends in $S$.
A repeated end would give a path of length four between two
vertices of $C$ of the same colour. Together with the shorter arc
of $C$, it would form a cycle of length at most ten. This is
impossible for $h=1$, since $g(K)\ge12$. For $h=0$, all vertices
on $C$ are unmarked and the marks are independent. Hence at most
two of the three internal vertices of the path are marked, whereas
every $10$-cycle has at least three marks of one colour.

No vertex of $S$ is adjacent to three of these ends. Otherwise, two
of the three corresponding vertices on $C$ are at distance at
most four along $C$. If they coincide, we obtain a $4$-cycle.
If they are distinct, the two paths of length three to the common
neighbour and the shorter arc of $C$ give a cycle of length at most
ten. For $h=0$, the common neighbour is unmarked because it has
three neighbours in $S$, and each path contains at most one mark.
This again contradicts the condition on $10$-cycles.

Since $d(A)=3\ell+d(S)-2p$ and the $p$ ends in $S$ are independent,
the first bound in~\eqref{eq:A} follows for $j\le2$. For $j\le11$,
the graph on $S$ contains at most one cycle. Indeed, two cycles
meeting in at most one vertex would require at least nineteen
vertices. Two cycles sharing more than one vertex would give three
internally disjoint paths between two vertices. Their pairwise
unions have length at least ten, so in total the paths have at least
fifteen edges and hence at least fourteen vertices. Thus $d(S)\ge j$.
If $\lambda=2p-d(S)>0$, then $r=j-p\le5$. Among the remaining $r$
vertices, let $y$ denote the number with the colour of $L$. Each of these $y$ vertices
is adjacent to at most two of the $p$ ends, so
\[
 e(G[S])\le\min\{3y,2y+3(r-y)\}\le\lfloor9r/4\rfloor\le2r+1.
\]
Substituting $d(S)=3j-2e(G[S])$ gives
$\lambda\le j-2p+2\le1$. Hence $2p=j+1$ and $d(S)=j$. In
particular, $S$ contains a cycle and $j$ is odd, so $j\ge11$.
This proves~\eqref{eq:A}.
\end{proof}

We now complete the proof of Proposition~\ref{both}.
Select $H$ at $(35,B,h)$ within $K$. By Claim~\ref{cl:smallsets}, every
large set has order at least $82$. By Lemma~\ref{selection}, any
subset of $H$ of cut size at most $B$ that is disjoint from a large
subset of $H$ has order less than $35$. We may therefore apply
\eqref{eq:smallsets} to any such subset. Among pairs $(R,i)$ with
$R\subseteq H$ large, $i\in\{6,7\}$ and $d(R)\le3i-3+h$, choose
one minimising $|R|+3i$. The pair $(H,7)$ is admissible. Every
vertex of $R$ has degree at least two in $R$, since deleting a
vertex of lower degree would decrease the cut size and leave a
large set.

Since $I(R)\subseteq I(K)$, it contains no $10$-cycle. Suppose that
$I(R)$ contains a $2\ell$-cycle $C$ with $\ell\in\{6,7\}$. As in
Claim~\ref{cl:shore}, $C$ satisfies the hypotheses of
Lemma~\ref{lem:hall}. The two parts $P,Q$ in that lemma partition
$\overline C$. Since $C\subseteq H$, the sets $P\setminus H$ and
$Q\setminus H$ partition $\overline H$. By $(E_h)$ we may label
the parts so that $d(Q\setminus H)\ge d(H)-h$. Put $J=P\cap H$.
By submodularity and~\eqref{eq:hall},
\[
 d(J)\le d(P)+d(H)-d(Q\setminus H)\le3\ell-3+h.
\]
All neighbours of $C$ lie in $R$, so both $J\cup C$ and
$A=R\setminus J$ satisfy the hypotheses of Claim~\ref{cl:shore}. Each of
$J$ and $A\setminus C$ contains exactly $\ell$ outside neighbours of
$C$, whence $d(J\cup C)=d(J)$. If $|J\cup C|<82$, then
\eqref{eq:smallsets} gives $|J\cup C|\le29$ for $\ell=6$ and
$|J\cup C|\le32$ for $\ell=7$. In either case $|J\cup C|-3\ell\le11$,
so $d(J)\ge3\ell-1$ by~\eqref{eq:A}, a contradiction. Thus
$|J\cup C|\ge82$ and $J$ is large. Comparing $(R,i)$ with $(J,\ell)$
and applying~\eqref{eq:cut} to $R,J$, we obtain, for $T=J\setminus R$,
\[
 0\le j=|A|-3\ell\le |T|-3i,\qquad
 d(A)+d(T)\le3(i+\ell)-6+2h .
\]
Since $A$ is disjoint from $J$, for $\ell=6$ the bound $d(A)\le16$
would imply $|A|\le29$ by~\eqref{eq:smallsets}, contrary
to~\eqref{eq:A}. For $\ell=7$, the same argument gives $d(A)>B$.
In both cases $d(T)\le3i-4+h$. As $T$ is disjoint from $R$,
\eqref{eq:smallsets} gives $j\le |T|-3i\le8$. The first two cases
of~\eqref{eq:A} both give $d(A)\ge3\ell$, so $d(T)\le3i-6+2h$.
Since $|T|\ge3i$, \eqref{eq:smallsets} now forces $i=7$, $h=0$
and $j\le2$. Thus~\eqref{eq:A} gives $d(A)\ge3\ell+j$.

Since $C\subseteq I(R)$ and $R$ has minimum degree two, at most
$\ell+j$ edges of $\partial(A)$ leave $R$. Hence at least $2\ell$
edges join $A$ to $J$. Since there are at most $3\ell-3$ edges in $\partial(J)$,
at most $\ell-3\le4$ remain to account for the marks of $K$ in $T$.
Since $d(T)\le15$, the refinement of~\eqref{eq:smallsets} gives
$|T|\le19$, contrary to $|T|\ge21$.

Thus $Y=I(R)$ has girth at least sixteen. By~\eqref{eq:interior},
$|Y|\ge63$ and $d(Y)\le38$. If $|Y|<144$, pruning gives
$25\le u\le143$ and $b\le\min\{38,143-u\}$. Substituting this bound
in~\eqref{eq:walk} with $q=8$ and $j=3$ gives a contradiction at
the endpoints $u=25,105,143$, and hence throughout the two intervals.
\end{proof}

Write $I^2(U)=I(I(U))$. We shall need lower bounds on the number of
marks on a short cycle in $I(U)$ or $I^2(U)$. Lemma~\ref{walk} then
gives lower bounds on the orders of these two subgraphs.

We now use a different selection rule. For integers $n\ge1$ and
$B\ge0$, we say that $U$ is \emph{selected} at $(n,B)$ within
$W\subseteq V(G)$ if it is inclusion-minimal subject to
$U\subseteq W$, $|U|\ge n$ and $d(U)\le B$. If $|U|\ge2n\ge4$,
then for every $T\subsetneq U$ with $0<|T|\le |U|/2$ we have
\begin{equation}\label{eq:minimal}
 e(T,\overline U)<e(T,U\setminus T),\qquad
 d(T)\le B\ \Longrightarrow\ |T|<n.
\end{equation}
Indeed, $|U\setminus T|\ge n$, so minimality gives
$d(U\setminus T)>B\ge d(U)$. Comparing these two cuts gives the first
inequality. The second assertion follows by applying minimality to
$T$. Taking $T$ first to be a singleton and then to consist of
the ends of an edge shows that each mark of $U$ has degree two in
$G[U]$ and that the marks form an independent set.

Suppose that $U$ satisfies~\eqref{eq:minimal} and that $C$ is a
$2\ell$-cycle in $I(U)$, where $6\ell-7\le B$ and $g(U)>\ell+4$. A chord of
$C$ or a vertex outside the cycle adjacent to two vertices of $C$
would yield a cycle of length at most $\ell+2$ in $U$. Thus $C$ is
induced and has $2\ell$ distinct neighbours outside $C$. Of the two
choices of $X,Z,L$ in Lemma~\ref{lem:hall}, take one
for which $K=(X\cup Z)\cap U$ has minimum order. Put
\[
 \begin{aligned}
 a&=e(L,X\cap U), & r&=e(L,X\setminus U),\\
 \sigma&=e(Z\cap U,U\setminus K), & \tau&=e(K,\overline U).
 \end{aligned}
\]
We use this construction only when $r\le2$. Since
$N(X)\subseteq Z\cup L$ and $|Z|=|X|-1$, we have
\[
 e(K,U\setminus K)=a+\sigma,\qquad
 \sigma\le3|Z|-e(X,Z)=a+r-3.
\]
In particular, $a\ge3-r>0$.

Form $S$ by adding to $K$ the vertices of $L$ with two neighbours
in $X$. Let $p$ be the number of vertices added and $w$ the number
of these with a neighbour in $X\setminus U$. By~\eqref{eq:minimal},
no vertex of $L$ has both neighbours in $X\setminus U$. Counting the
$a+r$ edges from $L$ to $X$ gives $p\ge a+r-\ell$, and clearly $w\le r$.
The two sets $X\cup Z$ from the Hall construction are disjoint and
avoid both $C$ and its neighbours. Our choice of $K$ therefore gives
$2|K|+4\ell\le|U|$. As $p\le \ell$, we have $0<s=|S|\le|U|/2$.

Each of the $p$ added vertices sends one edge to $C$. Of their
other $2p$ edges, $2p-w$ go to $K$ and $w$ leave $U$. Hence
\[
 e(S,U\setminus S)=a+\sigma-p+w,\qquad e(S,\overline U)=\tau+w.
\]
By~\eqref{eq:minimal}, each component of $G[S]$ contributes at least
one to the difference
\[
 \Delta=e(S,U\setminus S)-e(S,\overline U)=a+\sigma-p-\tau.
\]
Hence $G[S]$ has at most $\Delta$ components and at least $s-\Delta$
edges. Counting degrees gives $s\ge d(S)-2\Delta$. Moreover,
\[
 d(S)=2(a+\sigma-p+w)-\Delta\le6\ell-7,
\]
since $\sigma\le a+r-3$, $p\ge a+r-\ell$, $w\le r$, $a+r\le2\ell$ and
$\Delta\ge1$. Thus $d(S)\le B$, and~\eqref{eq:minimal} gives $s<n$.

For the rest of this construction, write $A=K\cup L\cup C$. We have
$d(A)=3\ell+\sigma-a+\tau$, and exactly $\ell-a+p-w$ vertices of $L$
are leaves of $G[A]$. Prune $A$ and let $u$ and $b$ count the
remaining vertices of degrees three and two, respectively. Then
$u+b\le|A|<n+3\ell$. Each leaf in $L$ reduces the cut size by at least
one when deleted. Subtracting their number from the bound on $b$
in~\eqref{eq:pruning} and using the bound on $u$ there, we obtain
\begin{equation}\label{eq:prune}
 \begin{aligned}
 u&\ge s-p+a-\sigma-\tau\\
  &\ge\max\{s-2(a+r)+7,\ 2(a-p+w-\Delta)\},\\
 b&\le 2\ell+3a+2r-2p+w-6-\Delta .
 \end{aligned}
\end{equation}
For the second lower bound on $u$, use
$s-p+a-\sigma-\tau=s+\Delta-2\sigma$ and $s\ge d(S)-2\Delta$.

Call the vertices of $C$ adjacent to $L$ the \emph{roots}. The
vertices of $L$ form level one. By the girth assumption, the $a$
edges from $L$ to $X\cap U$ have distinct ends in $X$. These ends
form level two, and $t$ of them are marked in $U$. In $G[K]$, the
neighbours of the vertices at level two form level three. Those neighbours
of level-three vertices that lie outside level two form level four.

We follow paths from roots through successive levels. Each vertex
at level two is reached by a unique such path. For $i\in\{3,4\}$,
two edges from level $i-1$ \emph{meet} if they share an end at
level $i$. If paths from distinct roots first meet there, we say
that the roots meet at level $i$ and call the union of the two
paths up to that vertex a \emph{joining path}.
For the following count, suppose that each vertex at level three
or four receives at most two edges from the preceding level.
We verify this in each application. Let $c_3,c_4$ count the
meetings at levels three and four, respectively.

There are $j=2a-t-c_3$ vertices of $Z$ at level three. Let $z$ be the
number of them marked in $U$. Since the marks are independent,
$z\le2(a-t)$. Let $v$ count the edges contributing to $\sigma$ that
have an end at level three. These $v$ ends are distinct, since every
vertex of $Z$ has at least two neighbours in $X$. At least
$\delta=\max\{0,v+z-j\}$ of the $v$ ends are marked in $U$ and hence are
leaves of $G[A]$. These leaves allow us to reduce the upper bound
on $b$ in~\eqref{eq:prune} by a further $\delta$.

Put $x=|X\cap U|$ and $y=|Z\cap U|$. Of the $3j$ incidences at
level three, $2a-t$ lead back to level two, $z$ leave $U$ and
$v$ lead to $U\setminus K$. The remaining edges reach level four,
where each meeting reduces the number of new vertices by one. Thus
\[
 x\ge a+3j-2a+t-z-v-c_4,\qquad 3(x-y)\le a-\sigma+\tau-2z.
\]
Indeed, the second inequality follows by comparing the degree sums
in the two colour classes of $K$, since
$3(x-y)=a-\sigma+\tau-2e(Z\cap U,\overline U)$.
Substituting $s=x+y+p$ in~\eqref{eq:prune} gives
$3u\ge6x+2a-2\sigma-4\tau+2z$.
Using the bound on $x$, $\tau=a+\sigma-p-\Delta$,
$\Delta\ge1$ and $\sigma\le a+r-3$ gives
\[
 3u+6c_4-4p\ge22a-12t-18c_3-4z-6v-6r+22.
\]
Using $v\le a+r-3$ first with $z\le2a-2t$ and then with
$z\le j+\delta-v$, we obtain
\begin{equation}\label{eq:levels}
 \begin{aligned}
 3u+6c_4-4p&\ge8a-4t-12r+40-18c_3,\\
 3u+6c_4-4p&\ge12a-8t-8r+28-14c_3-4\delta.
 \end{aligned}
\end{equation}

To deal with cycles of lengths $16$, $18$ and $20$, we first
derive two consequences of Lemma~\ref{walk}. Suppose that
the pruned graph has girth at least sixteen and $6\le u\le174$.
Consider the following two systems of inequalities.
\begin{subequations}
\begin{align}
 b&\le\min\{41,9u-35\},\qquad
 8b\le\min\{3u+240,7u+186\},\label{eq:case-a}\\
 u&\ge10,\qquad b\le53,\qquad 4b\le3u+94,\qquad
 10b\le3u+362.\label{eq:case-b}
\end{align}
\end{subequations}
We claim that~\eqref{eq:case-a} is impossible, whereas
\eqref{eq:case-b} implies that $(u,b)=(30,45)$ and that every edge
of the pruned graph joins vertices of different degrees.

Take $q=8$ in Lemma~\ref{walk}. The degree sum implies that $u$ is
even. For $u=6,8,\ldots,16$, the upper bounds on $b$ given
by~\eqref{eq:case-a} are $19,30,32,33,35,36$, respectively. For
$10\le u\le16$, the bounds from~\eqref{eq:case-b} are at least as
strong. Applying~\eqref{eq:walk} with $j=5$ for $u\le14$ and $j=4$
for $u=16$ leaves only $(u,b)=(14,35)$. For this pair,
\eqref{eq:weight} with $j_i=\lfloor(i+1)\rho\rfloor$ for
$0\le i<8$ gives $63/2\ge253/8$, a contradiction. The inequality
$B_8(u)>\min\{53,(3u+362)/10\}$ holds at $u=32,56,174$. By concavity
of $B_8$ on $[32,56]$ and $[56,174]$, it holds throughout
$[32,174]$, excluding both systems.

It remains to consider $18\le u\le30$. Under either system,
integrality gives $b\le30+u/2$. Substituting this bound
in~\eqref{eq:walk} with $j=4$ gives $4(u-17)(30-u)\le0$. Hence
$u=30$, and equality requires $b=45$. Only~\eqref{eq:case-b}
permits these values. Now $\rho=1/2$, and with the same choice
of $j_i$ both sides of~\eqref{eq:weight} equal $105/2$. Equality
in the term with $i=1$ requires $H_2\in\{1,2\}$. Since $\E H_2=1$,
exactly one of every two consecutive departures is from a vertex
of degree two. Thus each edge joins vertices of different degrees.

\begin{lemma}\label{lg-projections}
Let $\ell\in\{8,9,10\}$. Suppose that $U$ satisfies~\eqref{eq:minimal}
with $n=144$ and $B\ge6\ell-7$, and that $g(U)\ge16$.
\begin{enumerate}
\item[\textup{(i)}] If $\ell=8$, every $16$-cycle in $I(U)$ contains at
least three marks of $I(U)$ in the same colour class.
\item[\textup{(ii)}] If $\ell=9$, every $18$-cycle in $I^2(U)$ contains at
least seven marks of $I^2(U)$ in the same colour class.
\item[\textup{(iii)}] If $\ell=10$, every $20$-cycle in $I^2(U)$ contains
at least three marks of $I^2(U)$.
\end{enumerate}
\end{lemma}

\begin{proof}
Suppose that a $2\ell$-cycle $C$ violates the corresponding assertion.
Use the notation of~\eqref{eq:prune} and~\eqref{eq:levels}.
When $\ell=8$, each
edge counted by $r$ makes a distinct root a mark of $I(U)$. Since
all roots lie in the same colour class, $r\le2$. When $\ell=9,10$, we
have $L\subseteq I(U)$ and hence $r=0$. Each vertex at level two
that is marked in $U$ then makes its root a mark of $I^2(U)$.
In all three cases $u<144+3\ell\le174$.

Two paths from the same root cannot meet after diverging, since
they would form a cycle of length at most eight. A meeting at
level $i\in\{3,4\}$ thus gives a joining path of length $2i$
between distinct roots, with all internal vertices off $C$.
Two distinct such paths for
the same pair of roots would give distinct paths of length at most
six between their neighbours in $L$, and hence a cycle of length
at most twelve. Also, if two joining paths from a root share their
first $s$ edges, their union contains a path between the other
two roots. Its length is at most the sum of the lengths of the joining
paths minus $2s$, and its interior lies off $C$.

Suppose first that $\ell=8,9$. The distance between the roots
on $C$ is at most eight, since they lie in the same colour class.
The girth bound gives $c_3=0$ and implies that a meeting at level
four joins roots at distance eight on $C$. This rules out triple
meetings. If a vertex at level two participated in two meetings,
the other two roots would be at distance at most two on $C$.
The two paths and the shorter arc between those roots would then
contain a cycle of length at most $16-4+2=14$. Hence $2c_4\le a$.

For $\ell=9$, at most six roots are marked in $I^2(U)$, and only $p$
roots have two vertices at level two. Thus $t\le6+p$.
Equations~\eqref{eq:prune} and~\eqref{eq:levels} give
\[
 3u\ge5a+16,\qquad b\le\min\{11+3a,29+a\}.
\]
These bounds contradict~\eqref{eq:moore}. Indeed, $B_8(174)>53$.
At the other endpoint $u=(5a+16)/3$, concavity reduces the
comparison to $a=3,9,18$.

For $\ell=8$, the girth bound allows at most one meeting for each
pair of opposite roots. Exactly $a-p+w$ roots have a vertex at
level two, so $2c_4\le a-p+w$. Each vertex counted by $w$ is
marked in $U$, since it has a neighbour in $X\setminus U$.
Its neighbour at level two is therefore unmarked, and
$t\le a-w$. Substitution
in~\eqref{eq:prune} and~\eqref{eq:levels} gives
\[
 \begin{aligned}
 3u&\ge a+7p+w+40-12r,\\
 b&\le\min\{9+3a+2r-2p+w,\ 10+2a+2r-p+u/2\}.
 \end{aligned}
\]
Put $\lambda=a+r-p\le8$. Then $3u\ge\lambda+8p+w+40-13r\ge17$,
since $a\ge3-r$ and $r\le2$. Also
\[
 b\le\min\{9+3\lambda+p+w-r,\ 10+2\lambda+p+u/2\}\le33+p\le41.
\]
Combining the lower bound on $3u$ with these two bounds on $b$
and using $w\le r\le2$ gives
\[
 \begin{aligned}
 b-9u&\le-111+38r-23p-2w\le-35,\\
 8b-3u&\le32+23\lambda+7w+5r\le240,\\
 8b-7u&\le40+15\lambda+13r-w\le186.
 \end{aligned}
\]
Thus $u\ge6$ and~\eqref{eq:case-a} holds, a contradiction.

Now let $\ell=10$. At most two roots are marked in $I^2(U)$, so
$t\le\min\{2+p,4\}$. A meeting at level three must join opposite
roots, and each opposite pair gives at most one such meeting.
We claim that at least one root of each such pair is marked in
$I^2(U)$.

Suppose that neither root is marked in $I^2(U)$. Number the
vertices of the joining path $0,\ldots,6$ in order. The vertices
at positions $1,5$ belong to $I^2(U)$, and those at positions $2,4$
belong to $I(U)$. At least one of the two arcs of $C$ between the roots
contains at most one mark of $I^2(U)$. This arc and the joining
path form a $16$-cycle. If the vertex at position $3$ is unmarked
in $U$, the cycle lies in $I(U)$, where only the vertices at
positions $2,3,4$ can be marked. They do not all lie in the same
colour class, contrary to the case $\ell=8$.

The vertex at position $3$ is therefore marked in $U$. Its
neighbour $h$ off the $16$-cycle is the only outside neighbour
missing from $U$. The other fifteen neighbours are distinct by
the girth bound in $U$. Repeat the construction for this $16$-cycle,
writing $L_0$ for the eight outside neighbours in the colour class
opposite to $X$. Now $2|K|+31\le|U|$, which still gives
$|S|\le|U|/2$. If $h\notin L_0$, take $L=L_0$. Only the vertices
at positions $2,4$ can contribute to $r$, and the argument for
$\ell=8$ applies.

If $h\in L_0$, put $L=L_0\setminus\{h\}$ and set
\[
 a=e(L,X\cap U),\qquad r=e(\{h\},X).
\]
All seven vertices of $L$ lie in $I(U)$. Thus $a+r=e(L_0,X)$,
$r\le2$, $w=0$ and $p\ge a-7$. Edges from $h$ to $X\cap U$ also
contribute to $\tau$, so the formula for $\Delta$ is unchanged.
We have $\sigma\le a+r-3$ and $a\le14$, whence
$d(S)\le2(a+r+4)-1\le39$ and again $s<n$. In the formulas for
$|A|$, $d(A)$ and the number of leaves in $L$, the constant terms
each decrease by one. These changes cancel in~\eqref{eq:prune},
and the count in~\eqref{eq:levels} is unchanged.
Only the roots at positions $1,5$ and the possible mark on the
chosen arc can contribute to $t$. Hence $t\le3+p$. Using
$2c_4\le a-p$ and $t\le a$ as well gives
\[
 3u\ge\max\{a+7p+16,\ 5a+3p+4\},
\]
so $u\ge6$. With $\lambda=a-p\le7$, we have
\[
 b\le\min\{13+3\lambda+p,\ 14+2\lambda+p+u/2\}\le34+p\le41.
\]
The first lower bound on $3u$ gives $b-9u\le-35-23p$, and the
second gives $8b-3u\le100+19\lambda\le233$ and
$8b-7u\le108+11\lambda\le185$. This again contradicts~\eqref{eq:case-a}
and proves the claim.

Returning to the $20$-cycle, number the roots in cyclic order
modulo ten. Meetings at level three use disjoint pairs of opposite
positions, so $c_3\le2$. A meeting at level four joins positions
at cyclic distance four or five. No three positions are pairwise
at distance at least four, so a triple meeting is impossible.
Nor can an edge from a meeting vertex at level three take part
in a meeting at level four. Following either of its two incoming
paths would force a third position to be at distance at least
four from both members of an opposite pair.

In fact, none of the $2c_3$ positions used at level three can
participate again, even along a different branch. The two joining
paths would have lengths six and eight and share their first edge.
By uniqueness, their other ends would be distinct. They would be at
distance two on $C$, giving a cycle of length at most $6+8-2+2=14$. Moreover,
if a vertex at level three participated in two meetings at level
four, the other two roots would be at distance at most four on $C$,
giving a cycle of length at most $16-6+4<16$. Hence
\[
 c_4\le\min\{a-2c_3,\ a-t/2\}.
\]
Indeed, each of the $a$ vertices at level two has at most two
edges to level three, and each of the $t$ marked vertices has only
one. The meetings at level three exclude at least $2c_3$ of the
$a$ vertices from further consideration.

For $c_3>0$ we also have $2c_4\le16-4c_3+p$. To see this, call two
positions partners if their roots meet at level four. Each of
the $10-2c_3$ remaining positions has at most two partners, or
three if its vertex of $L$ has two neighbours in $X$. Indeed,
consecutive partners require distinct vertices at level two,
since $16-4+2<16$. The pairs at cyclic distance four form two
$5$-cycles on the positions. Each $5$-cycle loses $c_3$ vertices,
leaving at least two vertices with at most one neighbour on that
cycle. At each of these four positions, at most one of the two
potential partners at distance four remains. The only other
possible partner is the opposite position, consecutive to either
of them. Thus the bound on the number of partners decreases by
one at each of the four positions. Summing over the positions gives
$2c_4\le2(10-2c_3)+p-4$.

By~\eqref{eq:prune}, allowing for the additional $\delta$ leaves, we
have $b\le13+3a-2p-\delta\le43+p\le53$. Substituting $c_4\le a-2c_3$,
$a\ge2c_3$ and $t\le2+p$ in~\eqref{eq:levels} gives
$3u\ge2a-6c_3+32\ge28$, so $u\ge10$. The second inequality
in~\eqref{eq:levels} gives
\[
 4b-3u\le24+8t+14c_3+6c_4-12p\le\min\{94,104-6p\}.
\]
For the last inequality, if $c_3=0$, use $c_4\le a-t/2$ and
$a\le10+p$. If $c_3>0$, use $2c_4\le16-4c_3+p$ to obtain the bound
$\min\{92-p,108-9p\}$. In both cases $t\le\min\{2+p,4\}$.
Adding $6b\le258+6p$ gives $10b\le3u+362$. Thus~\eqref{eq:case-b}
holds, so $u=30$ and $b=45$.

The inequalities $45\le43+p$ and $90\le104-6p$ now force $p=2$,
and hence $a=12$. Since $\ell-a+p-w=0$, the bound on $b$ in
\eqref{eq:prune} applies to $d(A)$ itself. Thus $d(A)\le45=b$,
so pruning deleted no vertex. A vertex of $L$ with two neighbours in $X$
and its root are therefore adjacent vertices of degree three,
contrary to the equality condition for~\eqref{eq:case-b}.
\end{proof}

We can now construct the initial set for the proof of Theorem~\ref{main}.

\begin{proposition}\label{prop:initial}
There is a set $Y_0\subseteq V(G)$ with
\begin{equation}\label{eq:initial}
 |Y_0|\ge1060,\qquad d(Y_0)\le212,\qquad g(Y_0)\ge18.
\end{equation}
Every $18$-cycle in $G[Y_0]$ contains at least seven marks of $Y_0$,
and every $20$-cycle in $G[Y_0]$ contains at least three marks of $Y_0$.
\end{proposition}

\begin{proof}
We take $Y_0=I^2(W)$, where $U\supseteq V\supseteq W$ are three
sets satisfying~\eqref{eq:minimal} with $n=144$ and $B=41,47,53$,
respectively. Let $Y$ be the set given by Proposition~\ref{both}
and select $U$ at $(144,41)$ within $Y$.

Let $X$ be selected at $(144,B)$ within a subset of $Y$, where
$B\in\{41,47,53\}$. Then $g(X)\ge16$, and pruning $X$ gives
$u\ge144-53=91$ by~\eqref{eq:pruning}. Since $B_8(91),B_8(200)>53$,
concavity and~\eqref{eq:moore} imply
$u>200$. Thus pruning leaves more than $144$ vertices and does
not increase the cut size. By minimality, it deletes no vertex.
In~\eqref{eq:walk} take $q=8$ and $j=0$. With $b\le53$ this
excludes $200\le u\le280$, and with $b\le41$ it excludes
$200\le u\le360$. Hence $|I(X)|=u$, and
\begin{equation}\label{eq:initial-interior}
 u>
 \begin{cases}
  360 &\text{if } d(X)\le41,\\
  280 &\text{if } d(X)>41.
 \end{cases}
\end{equation}
If $d(X)>41$, then $|X|=u+d(X)>280+41$. Otherwise $u>360$.
Thus $|X|>288$, as required for~\eqref{eq:minimal}.

For $(X,Z)=(U,V)$ or $(V,W)$, let $B=41$ or $47$, respectively. If
$X$ satisfies~\eqref{eq:minimal} with $B+6$ in place of $B$, let
$Z=X$. Otherwise some $T\subseteq X$ satisfies $144\le|T|\le|X|/2$
and $d(T)\le B+6$. Each of $T$ and
$X\setminus T$ has at least $144$ vertices. We can choose one of
them with cut size at most $B+6$ and at most $23$ edges to
$\overline X$. Indeed, if $e(T,\overline X)\ge24$, then
\[
 \begin{aligned}
 e(X\setminus T,\overline X)&\le B-24\le23,\\
 d(X\setminus T)&\le2B+6-48\le B+6.
 \end{aligned}
\]
Let $Z$ be selected at $(144,B+6)$ within a part satisfying both
bounds.
When $Z\subsetneq X$, at most $23$ vertices of $Z$ lie outside
$I(X)$, each of degree two in $G[Z]$. Delete them to obtain
$Z\cap I(X)$. Each deletion increases the cut size by at most
one and decreases the difference between the order and the
cut size by at most two.

We claim that $|I(X)|>650$ for each $X\in\{U,V,W\}$. For $q=9$,
$k=1$ and $j_0=\cdots=j_8=0$, \eqref{eq:weight} applies to the graph obtained
by pruning $I(U)$ and, for each of the above pairs with $Z\subsetneq X$,
to the graph obtained by pruning $Z\cap I(X)$.
By Lemma~\ref{lg-projections}, every $16$-cycle in $I(U)$ or $I(X)$
contains at least three marks there. If the cycle survives pruning,
these marks have degree two in the pruned graph. For $I(U)$,
\eqref{eq:interior} and~\eqref{eq:initial-interior} give $b\le82$
and $u>360-82=278$. For $Z\cap I(X)$, the preceding deletion bounds
give $b\le76$ and $u>280-46=234$. In either case the inequality
\[
 u+b/2\ge1022-4097\rho
\]
rules out $u\le650$. Every surviving vertex of degree three belongs
to $I(U)$ in the first case and to $I(Z)$ in the second. This
proves the claim.

To bound $|I^2(W)|$ from below, put $T=W\cap I^2(V)$. If $W=V$,
two applications of~\eqref{eq:interior} give $d(T)\le4d(V)\le188$.
Since $|T|\ge|I(V)|-2d(V)$, pruning $T$ gives
$u>650-6\cdot47>360$. Otherwise put $t=e(W,\overline V)\le23$.
The vertices of $W\setminus T$ fall into three classes. These are
the marks of $V$ in $W$, their neighbours in $W$, and the remaining
vertices in $W$ adjacent to marks of $V$ outside $W$. Their
respective sizes are at most $t$, $2t$ and $53-t$, so $|W\setminus
T|\le99$. When the classes are deleted in this order, each vertex
has degree at most two at the time of deletion, so the cut size
increases by at most one per vertex. Thus
\[
 b\le d(T)\le152,\qquad u>650-99-152>360.
\]

By Lemma~\ref{lg-projections}, $I^2(V)$ contains no $16$-cycle,
and each of its $18$-cycles contains at least seven marks.
Apply~\eqref{eq:walk} to the graph obtained by pruning $T$, taking
$(q,k)=(10,3)$. Since $b\le188$, taking $j=2$ on $[360,500]$ and
$j=1$ on $[500,910]$ gives $u>910$. If $b>152$, then $W=V$ and
$|T|\ge u+b>1060$. If $b\le152$, taking $j=0$ now gives
$|W|\ge u>1300$. By~\eqref{eq:interior}, passing from $W$ to
$I^2(W)$ deletes at most $3d(W)$ vertices. In either case
$|Y_0|\ge1060$, and $d(Y_0)\le4d(W)\le212$ by~\eqref{eq:interior}.

Since $Y_0\subseteq I^2(V)$, we have $g(Y_0)\ge18$. Every mark
of $I^2(V)$ that lies in $Y_0$ is also a mark of $Y_0$, so each
$18$-cycle in $Y_0$ contains at least seven marks of $Y_0$.
Part~\textup{(iii)} of Lemma~\ref{lg-projections} applied to $W$
gives the assertion for $20$-cycles.
\end{proof}

\section{Proof of Theorem~\ref{main}}\label{sec:proof}

Starting with the set $Y_0$ given by Proposition~\ref{prop:initial},
we construct a sequence $(Y_i)_{i\ge0}$ of subsets of $V(G)$.
For each integer $i\ge0$, put $\beta_i=212\cdot4^i$ and
\begin{equation}\label{eq:parameters}
 (q_i,n_i)=
 \begin{cases}
  (11,1060)           &\text{if } i=0,\\
  (8+5i,2\beta_i+848) &\text{if } i\ge1.
 \end{cases}
\end{equation}
We require that $Y_i$ satisfy $|Y_i|\ge n_i$ and $d(Y_i)\le\beta_i$.
We also require that $2q_i$ be a lower bound on cycle lengths in $G[Y_i]$, with the
following exceptions. For $i=0$, the exceptions are $18$-cycles with
at least seven marks of $Y_0$ and $20$-cycles with at least three
marks of $Y_0$. For $i=1$, they are $24$-cycles with at least nine
marks of $Y_1$.

\begin{lemma}\label{lem:iteration}
Let $i\ge0$. If $Y_i$ satisfies the above conditions for $i$, then
some subset $Y_{i+1}$ of $Y_i$ satisfies them for $i+1$.
\end{lemma}

\begin{proof}
Write $B=\beta_i$, $q=q_i$ and $n=n_i$.
Select $U$ at $(n,B)$ within $Y_i$, and let $u,b$ be
the counts obtained by pruning $U$. Any mark of $Y_i$ on a
surviving cycle has degree two in the pruned graph. Hence the
cycle conditions on $Y_i$ give the corresponding bounds on the
number of degree-two vertices in Lemma~\ref{walk}. For $i=0$,
\eqref{eq:pruning} gives $u\ge848$, so~\eqref{eq:walk} with $q=11$,
$k=1$ and $j=0$ yields $u>3100$. For $i\ge1$, we show that $u>12B$
by comparing $B_q$ with $B$ on $[n-B,12B]$ in~\eqref{eq:moore}.
When $i=1$, we have $u\ge n-B=2B$ and $b\le B$, so
$13\rho\le13/4$ and we may take $k=4$. By~\eqref{eq:power}, the
two endpoint comparisons reduce to
\[
 849^4<2^{39},\qquad 5089^{19}<2^{234}.
\]
For $i\ge2$ there are no exceptional cycles, so we may take $k>q$.
We compare at $B$ and $12B$, since $n-B=B+848$. At $i=2$ we have
\[
 \log_2(1+B/2)<3q/5,\quad \log_2(1+6B)<18q/19.
\]
As $i$ increases by one, each logarithm increases by less than two
and each upper bound increases by at least three. Concavity
therefore gives the desired comparison on the whole interval.
In all cases $|U|>2n$, so~\eqref{eq:minimal} holds. By minimality,
pruning deletes no vertex, and $|I(U)|=u$.

Every exceptional cycle in $U$ contains a mark of $Y_i$, hence
a mark of $U$, and loses a vertex on passing to $I(U)$.
Suppose that $I^2(U)$ contains a $2\ell$-cycle $C$ with $q\le\ell\le
q+4$. For $i=0$, the only cases relevant to the cycle condition on
$Y_1$ are $\ell=11$ and $\ell=12$, the latter with at most eight
marks of $I^2(U)$ on $C$. In these ranges $6\ell-7\le B$.
Since $U\subseteq Y_i$, the cycle conditions on $Y_i$ give
\[
 g(U)\ge
 \begin{cases}
  18 &\text{if } i=0,\\
  24 &\text{if } i=1,\\
  2q &\text{if } i\ge2.
 \end{cases}
\]
In each case $g(U)>\ell+4$. We may therefore apply the construction leading
to~\eqref{eq:prune} and~\eqref{eq:levels}. Since $L\subseteq I(U)$,
we have $r=0$. From now on, $u,b$ refer to the graph obtained by
pruning the set $A$ of that construction.

Suppose that a first meeting occurs at level three or four.
The two paths reaching it start at distinct roots, since otherwise
they would give a cycle of length at most eight. Combining the
joining path with the shorter arc of $C$ gives a cycle of length at
most $\ell+8$.
Only the internal vertices of the joining path can be marked in $U$.
There are at most seven such vertices, so independence allows at
most four marks.

If $i\ge1$, then $\ell+8<2q$. Even the exceptional $24$-cycles at
$i=1$ require nine marks, so no such meeting occurs. Using $t\le a$
in~\eqref{eq:levels} gives $3u\ge4a+40$. Since $a-p\le\ell$ and
$a\le2\ell$, \eqref{eq:prune} gives
$b\le2\ell+3a-2p-7\le\min\{6\ell-7,4\ell+a-7\}$. Thus
\[
 \begin{aligned}
 3u&\ge4a+40,\qquad u<n+3\ell<4B,\\
 b&\le\min\{6q+17,4q-1+3u/4\}.
 \end{aligned}
\]
Since $a\ge3$, we have $u>16$. The pruned graph lies in $U$ and
has girth at least $2(q-1)$, so~\eqref{eq:moore} with $q-1$ in
place of $q$ gives $b\ge B_{q-1}(u)$. By concavity, it suffices to show that
$B_{q-1}(u)$ exceeds $4q-1+3u/4$ at $u=16,40$ and $6q+17$ at
$u=40,4B$. At $16$ and $40$ the required differences
are positive for $q=13$ and increase linearly with $q$. At $4B$,
we have $\log_2(1+2B)<9+2i\le11(q-1)/12$, so
$B_{q-1}(4B)>6B/11>6q+17$. Concavity now gives a contradiction.

It remains to consider $i=0$. A meeting cannot give an $18$-cycle,
since such a cycle requires seven marks. On a $22$-cycle the
distance between two roots is even and at most ten. Thus a meeting
is possible only when $\ell=12$, and then only at level four between
opposite roots. In particular, no three edges meet. The
resulting $20$-cycle must have at least three marks of $U$. The
first and last internal vertices of the joining path lie in $I(U)$.
By independence, the marks must occupy positions $2,4,6$ along
the path. Both roots are therefore marked in $I^2(U)$. Each pair
of opposite roots meets at most once, since two joining paths
would give distinct paths of length six between the same vertices
of $L$ and hence a cycle of length at most twelve.
Thus $2c_4\le\min\{a,8\}$ and $t\le8+p$ when $\ell=12$.
When $\ell=11$, we have $c_4=0$ and $t\le a\le11+p$.
For $\ell=12$, substituting $t\le a$ and $2c_4\le a$ in the first
inequality of~\eqref{eq:levels} gives $3u\ge a+40$. Using
$t\le8+p$ and $c_4\le4$ instead gives $3u\ge8a-16$.
Both bounds also hold for $\ell=11$. Together with
\eqref{eq:prune} and $a-p\le\ell$, these give
\begin{equation}\label{eq:first-step}
 3u\ge\max\{a+40,8a-16\},\quad
 b\le\min\{17+3a,41+a\}.
\end{equation}
We have $3\le a\le24$ and $u<n+3\ell\le1096$. Every surviving
$18$-cycle retains at least seven marks. Thus
\eqref{eq:walk} with $(q,k,j)=(10,3,0)$ and $b\le65$ rules out
$600\le u<1096$. For $a=3,8,12,24$, the value of $B_9(u)$ exceeds
the upper bound on $b$ in~\eqref{eq:first-step} both at $u=600$ and
at $u=\max\{a+40,8a-16\}/3$. By concavity the same strict inequality
holds throughout the remaining range, again a contradiction.

For $i=0$ we have excluded all $22$-cycles and all $24$-cycles
with fewer than nine marks in $I^2(U)$. For $i\ge1$ we have
excluded all lengths $2q,2q+2,\ldots,2q+8$, and $q_{i+1}=q+5$.
Since $I(U)$ already has girth at least $2q$ and $G$ is bipartite,
the set $Y_{i+1}=I^2(U)$ satisfies the cycle condition for $i+1$.
By~\eqref{eq:interior}, $d(Y_{i+1})\le4B=\beta_{i+1}$ and
$|Y_{i+1}|\ge |I(U)|-2B$. For $i=0$ this last bound exceeds
$3100-424>n_1$. For $i\ge1$ it exceeds $10B\ge8B+848=n_{i+1}$.
\end{proof}

\begin{proof}[Completion of the proof of Theorem~\ref{main}]
Equation~\eqref{eq:initial} and the bounds on the numbers of marks
in Proposition~\ref{prop:initial} show that $Y_0$ satisfies the
conditions for $i=0$. Repeated application of
Lemma~\ref{lem:iteration} gives $Y_i\subseteq V(G)$ with $|Y_i|\ge
n_i$ for every $i\ge0$.
By~\eqref{eq:parameters}, $n_i\to\infty$, contradicting the
finiteness of $G$. Hence Conjecture~\ref{conj:fjls} holds.

For the girth bound, consider a construction starting with $r$ graphs,
each a copy of
$K_{3,3}$ or the Heawood graph. The $r-1$ star products delete
$2(r-1)$ vertices. Thus some copy loses at most one vertex.
Both graphs are vertex-transitive and have nonspanning shortest
cycles of lengths four and six, respectively. Hence a shortest
cycle of that copy survives.
\end{proof}

\section*{Acknowledgements}
This work was supported in part by the National Natural Science Foundation
of China (Nos.~12471321 and 12331013), the Fundamental Research Funds for the Central Universities (No. KYAJBRC26004536) and the Hebei Provincial
Key Laboratory of Mathematical Theory and Analysis for Network and Data Science.

\section*{Declaration of competing interest}

The authors declare that they have no known competing financial interests or personal
relationships that could have appeared to influence the work reported in this paper.

\section*{Declaration of generative AI use}

During the preparation of this work, the authors used artificial intelligence (AI)
to conduct literature searches and to improve the language and readability of the manuscript.

\end{document}